\documentclass[journal]{IEEEtran}
\usepackage{amsmath,amssymb,amsthm,mathtools,mathrsfs,booktabs,graphicx,microtype,pgfplots}
\usepgfplotslibrary{fillbetween}
\usepackage{cite}
\usepackage[hidelinks]{hyperref}
\allowdisplaybreaks[2]
\newtheorem{theorem}{Theorem}[section]
\newtheorem{proposition}[theorem]{Proposition}
\newtheorem{lemma}[theorem]{Lemma}
\newtheorem{corollary}[theorem]{Corollary}
\theoremstyle{remark}

\newtheorem{example}{Example}
\newcommand{\R}{\mathbb R}
\newcommand{\U}{\mathcal U}
\newcommand{\cR}{\mathcal R}

\newcommand{\cC}{\mathcal C}
\newcommand{\D}{\mathrm D}

\newcommand{\dd}{\,\mathrm d}
\newcommand{\norm}[1]{\lVert#1\rVert}

\newcommand{\Ind}{\operatorname{Ind}}
\newcommand{\co}{\operatorname{co}}
\newcommand{\id}{\mathrm{id}}
\usepackage{color}
\begin{document}
\title{Variational Reconstruction and Topological Certification of Projected Reachable Sets}
\author{Roman~Chertovskih ~\IEEEmembership{Member,~IEEE},
Nikolay~Pogodaev,
Maxim~Staritsyn, and~A.~Pedro~Aguiar~\IEEEmembership{Senior Member,~IEEE}%
\thanks{M. Staritsyn, R. Chertovskih, and A. P. Aguiar acknowledge support from FCT, I.P./MECI through national funds: SYSTEC (UID/00147/2025, DOI: 10.54499/UID/00147/2025), ARISE (LA/P/0112/2020, DOI: 10.54499/LA/P/0112/2020), and project 2023.09597.CBM. N. Pogodaev acknowledges support from the Ministry of Education and Science of Russia (project 121041300060-4). (Corresponding author: Roman Chertovskih.)}%
\thanks{R. Chertovskih, M. Staritsyn, and A.~P. Aguiar are with the Research Center for Systems and Technologies (SYSTEC), ARISE, Department of Electrical and Computer Engineering, Faculdade de Engenharia, Universidade do Porto, 4200-465 Porto, Portugal (e-mail: roman@fe.up.pt; staritsyn@fe.up.pt; pedro.aguiar@fe.up.pt).}%
\thanks{N. Pogodaev is with the Matrosov Institute for System Dynamics and Control Theory (ISDCT SB RAS), Irkutsk, Russia (e-mail: nickpogo@gmail.com).}%
}

\markboth{Manuscript for IEEE Transactions on Automatic Control}%
{Chertovskih \MakeLowercase{\textit{et al.}}: Variational Reconstruction and Topological Certification of Projected Reachable Sets}

\maketitle
\begin{abstract}
Can the reachable set (RS) of a control system, or its image under a given observation map, be reconstructed from objects of lower dimension? Our approach to this question relies on an elementary class of control variations obtained by switching between admissible controls at a variable time. Allowing several switches, we generate a family of maps defined on simplices whose topological properties enable us to establish the reachability of entire regions from their parametrized contours without reconstructing the RS itself. This approach provides complete reconstruction of the (projected) RS for certain classes of nonlinear systems and has natural applications to optimal control problems, including the certification of global solutions.
\end{abstract}


\IEEEpeerreviewmaketitle

\section{Introduction}\label{sec:intro}

\IEEEPARstart{T}{he} reconstruction of a reachable set (RS) or, more generally, of the family of reachable sets evolving over time, is a fundamental and challenging problem in control theory. These sets provide a geometric foundation for system analysis, verification, and optimal control. Their reconstruction, however, is typically much more computationally demanding than solving an individual control problem, since an RS aggregates information about the system's response to infinitely many admissible controls and may exhibit remarkably complex geometry, particularly for nonlinear systems.

In many applications, however, reconstructing the full RS
may be unnecessary, as only its image under a vector-valued
map is of interest. The components of this map, which we
call \emph{observables}, may represent terminal costs,
constraints, or other quantities relevant to the problem
at hand. We refer to the resulting image as the
\emph{projected reachable set} (PRS). This viewpoint is
particularly useful for high- or infinite-dimensional
systems, where low-dimensional observations may be directly
relevant to the problem formulation or serve as a basis
for tomographic analysis of the full RS.

The question is then whether such projected sets can be
characterized without exploring the entire space of
admissible controls. In this paper, we investigate this
question by considering simple families of control
variations obtained by switching between prescribed
admissible controls. As the switching times vary, the
corresponding terminal observations trace curves or,
more generally, higher-dimensional surfaces within the
PRS. The central observation is that these relatively
simple objects can provide information not only about
the observations they explicitly generate, but also
about entire regions of the PRS.

\textbf{A guiding 
example.}
To illustrate the idea, consider the double-integrator with the state $x=(x_1,x_2)\in\R^2$:
\begin{equation*}\label{eq:intro_double_integrator}
\dot x_1(t)=u(t),\quad
\dot x_2(t)=x_1(t), \quad x(0)=0.
\end{equation*}
We are interested in the set of all
states $x(1)$ attainable at the fixed terminal time
$T=1$ under measurable controls $u$, $|u(t)|\leq 1$. Since the full state
is viewed as the observation, the PRS coincides with the
usual planar RS.

Rather than considering all admissible controls,
let us start with just two constant ones,
$u_\pm\equiv \pm 1$. Integrating the
system over $[0,1]$ under these controls gives two
terminal states $p=(1,1/2)$ and $q=(-1,-1/2),$
respectively. Clearly, both points belong to the RS,
but they provide very limited information about
its geometry.

We can obtain considerably more information by
allowing a single switch between these two controls.
Specifically, let $s\in[0,1]$ denote the switching
time, and consider the control that applies $u_-$
on $[0,s)$ and $u_+$ on $[s,1]$. As $s$ varies,
the corresponding terminal states trace the curve
\begin{equation*}\label{eq:intro_switching_curves}
s \mapsto \gamma^{-+}(s)
=
(1-2s,\;\tfrac12-2s+s^2).
\end{equation*}
Reversing the switching order, that is, applying
$u_+$ before $s$ and $u_-$ afterwards, gives
a second curve
\begin{equation*}
s \mapsto \gamma^{+-}(s)
=
(2s-1,\;-\tfrac12+2s-s^2).
\end{equation*}
Both curves connect $p$ and $q$, but follow
different paths. Together, they form a simple
closed contour enclosing a two-dimensional region. Every point on these curves is reachable by
construction. 
What is less obvious
is that \emph{every point in the enclosed region
is also reachable}, even though the corresponding
controls have not yet been identified. Moreover,
for this particular system, the enclosed region
coincides with the \emph{entire} RS.

This example illustrates the main idea underlying
our approach: by studying how terminal observations
vary under simple control switchings, one can
obtain information about entire reachable regions
without explicitly exploring all admissible controls.
It also raises three natural questions.
First, why does a closed contour generated by
control switchings guarantee reachability of
the points in its interior?
Second, under what conditions does the enclosed
region coincide with the complete PRS, rather
than merely providing a reachable subset?
Third, how can such constructions be exploited
to reduce the complexity of terminal optimal
control problems?

\textbf{Main ideas.}
The key observation is that the reachability
of regions enclosed by switching curves is
not specific to the double integrator, but
follows from a more general topological
principle. When these curves form a simple
closed contour, the entire enclosed region is
reachable. This follows from the contractibility
of the admissible control space and a homotopy
argument, without requiring convexity of the PRS
or special structural assumptions on the dynamics.

Importantly, this provides a \emph{reachability
certificate}, not necessarily a complete
reconstruction of the PRS. While the enclosed
region is guaranteed to be reachable, other
reachable observations may lie outside it.
The double-integrator example illustrates the
stronger situation in which the enclosed region
coincides with the entire PRS. Establishing
structural conditions under which such complete
reconstruction is possible is one of the main
objectives of this work.

The approach extends to higher-dimensional
observations by considering multiple switching
times and combining elementary control variations
according to directed graphs. These constructions
define maps on simplices whose topological
properties can certify reachable regions in
$\R^d$. The resulting framework connects
finite-dimensional control parametrizations
with methods from algebraic topology, providing
tools for reachability certification and,
under additional conditions, exact PRS
reconstruction.

\textbf{State of the art.}
The study of reachable sets (RSs) has developed
along several complementary directions, including
the characterization of their geometry and topology,
the identification of restricted classes of controls
that preserve reachability, and the use of topological
methods to establish controllability properties.

A first line of research concerns the geometric and
topological structure of RSs. Under suitable hypotheses,
closed attainable sets in the plane admit a topological
classification \cite{Gronski1978}. For nonlinear systems
in low dimensions, generic assumptions allow a precise
description of RSs for sufficiently small time horizons
and, in certain cases, a local time-optimal synthesis
\cite{KrenerSchattler1989,SchattlerMulti1989}.
Other results characterize the shape of RSs under
additional constraints on the controls. For linear
systems with integral constraints, RSs approach a
limit shape as the time horizon tends to zero, with
an estimate of the convergence rate
\cite{GoncharovaOvseevich2016}. For nonlinear systems
with isoperimetric constraints, conditions on the
controllability Gramian of the linearized dynamics
ensure convexity and an asymptotically ellipsoidal
shape \cite{Gusev2020SmallTime}.
Analytic descriptions of nonconvex planar sections
of RSs have also been obtained for particular models,
including the Dubins car \cite{PatskoFedotov2020},
while boundary properties of RSs defined by nonlinear
control-to-state mappings are investigated in
\cite{Gusev}. These works illustrate both the
richness of reachable-set geometry and the role
of system-specific assumptions in obtaining
precise characterizations.

A second direction investigates whether reachability
can be preserved when controls are restricted to
simpler, finite-dimensional families. For linear
systems, complete controllability is equivalent
to controllability within a finite-dimensional
family of piecewise-constant controls with
preassigned switching times \cite{Furi1985Linear}.
For certain analytic nonlinear systems, bang-bang
controls can be used with an a priori bound on
the number of switches
\cite{Sussmann1979,SharonMargaliot2007}.
Further results establish reachability of interior
states or controllability under restrictions to
piecewise-constant and relay controls
\cite{Grasse1995Interior}. Finite-dimensional
open-loop control generators for nonlinear systems
were also constructed under appropriate hypotheses
in \cite{Sontag1988Generators}.
These results show that, under suitable conditions,
finite-dimensional control families can retain
important reachability properties despite the
infinite-dimensional nature of the admissible
control space.

A third direction uses topological arguments to
establish reachability and controllability.
Topological methods provide criteria ensuring
that the image of a mapping contains interior
points or covers prescribed segments and
neighborhoods, with applications to control
\cite{Warga1981Bounding,Grasse1983Covering}.
For nonlinear systems, topological degree and
homotopy methods have been used to establish
local or global controllability through
finite-dimensional families of controls
\cite{Furi1985Topological,KryszewskiPlaskacz1994};
see also~\cite[Sec.~5.6]{EmelyanovEtAl2007}.
Higher-order conditions for conical controllability
and a criterion involving a topological index
were developed in
\cite{Warga1988Conical,FangWarga1992Index}.
These approaches demonstrate how topological
properties of control-to-state mappings can
establish reachability without requiring an
explicit characterization of every attainable
state.

The present work builds on these complementary
perspectives by combining simple switching
variations with topological arguments to
certify regions of projected reachable sets.
The emphasis is on constructing explicit
finite-dimensional families of controls
whose terminal observations provide geometric
information about the PRS, and on identifying
conditions under which these constructions
yield an exact reconstruction. This connects
the geometric study of reachable sets with
finite-dimensional control parametrizations
and topological reachability certificates.

We leave the extensive literature on point-
and set-based numerical methods for RS
approximation outside this review, since
numerical reconstruction of the RS is beyond
the scope of the present study; possible
steps in this direction are outlined in
the concluding Section~\ref{sec:conclusion}.

\textbf{Goals and roadmap of the paper.}  The main goal of this work is to demonstrate the power of the formulated approach through a series of connected results, each of independent interest, but not exhausting the range of possible applications.

Section~\ref{sec:elementary} formalizes the mentioned simplicial structure based on specified control variations and establishes some of its topological properties, including a sufficient condition for reachability of entire regions of the PRS in terms of the topological index, bounds on the number of control switches,
and a result on the completeness of the reconstruction under
successive extensions of the family of controls. In
Section~\ref{sec:two}, we identify structural classes
of nonlinear systems admitting exact reconstruction
of the PRS and establish verifiable sufficient conditions for small time
horizons in terms of Lie brackets of the driving vector fields. Applications to terminal optimal control problems are presented in Section~\ref{sec:oc}.

\section{Control-affine systems, observables and projected reachable sets}

Let $f^j \colon X \doteq \R^n \to X$, $j = 0, \ldots, m$, be given vector fields (VFs), $\mathrm x_0 \in X$ be fixed, and $U \subset \R^m$, $m \geq 1$, be a nonempty compact convex polytope. Adopting Einstein's summation convention, we write $f(\mathrm x, \mathrm u) \doteq f^0(\mathrm x) + \mathrm u_j f^j(\mathrm x)$ and consider the control system
\begin{equation}\label{eq:system}
 \begin{aligned}
 \dot x = f(x, u), \quad
 x(0) = \mathrm x_0.
 \end{aligned}
\end{equation}
We use upright letters for state and control values and italic letters for trajectories and control functions. 
For a fixed finite time horizon \(I \doteq [0, T]\), $T > 0$, we specify the set of admissible controls as $\U_T \doteq L^\infty(I;U)$, and endow it with the weak* topology $\sigma(L^\infty, L^1)$ of the duality $L^\infty(I;\R^m) \cong (L^1(I;\R^m))'$; since $U$ is convex the topological space $(\U_T, \sigma(L^\infty, L^1))$ is compact and metrizable. All relations involving controls are understood almost everywhere (a.e.) with respect to (w.r.t.) the Lebesgue measure $\mathcal L^1$ on $\R$.

We impose the following \textbf{regularity assumption \textup{(A)}}: all $f^j$
belong to the class $C^\infty(X;X)$
and have globally bounded first derivatives $\D f^j$. For each $u \in \U_T$ and each  initial condition $x(s) = \mathrm x$, $s \in I$,
$\mathrm x \in X$, equation~\eqref{eq:system} has a unique
Carath\'eodory solution $t \mapsto \Phi^u_{s, t}(\mathrm x)$ on $I$; the solutions form an
evolution family $\Phi^u_{s, t} \colon X \to X$, $0 \leq s, t \leq T$, of $C^\infty$ diffeomorphisms on $X$, which we call the \emph{flow} of \eqref{eq:system}:
\(
\Phi^u_{s, s} = \mathrm{id}_X\), \(\Phi^u_{s, t} \circ \Phi^u_{r, s} = \Phi^u_{r, t}\).
We denote by $t \mapsto x_t^u \doteq x^u(t) = \Phi^u_{0, t}(\mathrm x_0)$ the unique trajectory starting from $\mathrm x_0$ under the control $u$; by Gr\"onwall's inequality, the values of all trajectories $x^u$, $u \in \U_T$, lie in a common compact set
$D \subset X$.

Let $\Psi \in C^\infty(X;\R^d)$, $d \geq 1$, be a given observable, and introduce the corresponding terminal observation map as
\[
\mathcal E_T \colon \U_T \to \R^d, \ \ \ \ \mathcal E_T(u) \doteq \Psi(x_T^u).
\]
The latter defines the \emph{projected reachable set (PRS)} of the system \eqref{eq:system} (with the class $\U_T$ of control inputs, at time $T$):
\begin{equation}\label{eq:reach}
 \cR_T^\Psi(\mathrm x_0)
 = \{\Psi(x_T^u) \colon u \in \U_T\} \subset \R^d;
\end{equation}
the RS itself corresponds to the choice $d = n$ and $\Psi = \mathrm{id}_X$. Since the map $\mathcal E_T$ is weak* continuous (see Appendix~\ref{app:topology}), the PRS~\eqref{eq:reach} is compact.

\section{Nonlocal variations of controls and related simplicial structures}
\label{sec:elementary}

Fix $T > 0$ and $u \in \mathcal U_T$. For any $v \in \U_T$ and $s \in I$, we define the new control $v \triangleright _s u \in \U_T$  by joining $v$ and $u$ at time $s$: $v \triangleright _s u$ equals $v$ on $[0, s)$ and $u$ on $[s, T]$.

The map $s \mapsto v \triangleright _s u$ generates a parametrization
\[
 \gamma^{uv} \colon I \to \R^d, \quad \gamma^{uv}(s) \doteq
 \Psi \!\left(\Phi^u_{s, T} \circ
 \Phi^v_{0, s}(\mathrm x_0)\right),
\]
where $\gamma^{uv}(s) \in \cR_T^\Psi(\mathrm x_0)$ for all $s \in I$ and, in particular,
$\gamma^{uv}(0) = \Psi(x_T^u)$ and
$\gamma^{uv}(T) = \Psi(x_T^v)$. Under Assumption \textup{(A)}, $\gamma^{uv}$ is Lipschitz and its derivative at a.a. $s$ is given by~\cite{sbornik}:
\begin{equation}\label{eq:switching-derivative}
\dot\gamma^{uv}(s) =
 \D \Psi(y_s)\D \Phi^u_{s, T}(x_s^v)[f(x_s^v, v(s)) - f(x_s^v, u(s))],
\end{equation}
where $y_s \doteq \Phi^u_{s, T}(x_s^v)$. Reversing the order of controls gives another curve $\gamma^{vu}$ with the same endpoints, which need not coincide with $\gamma^{uv}$; we call these curves \emph{elementary}.

\begin{figure}[t]
\centering
\includegraphics[width=.96\columnwidth]
 {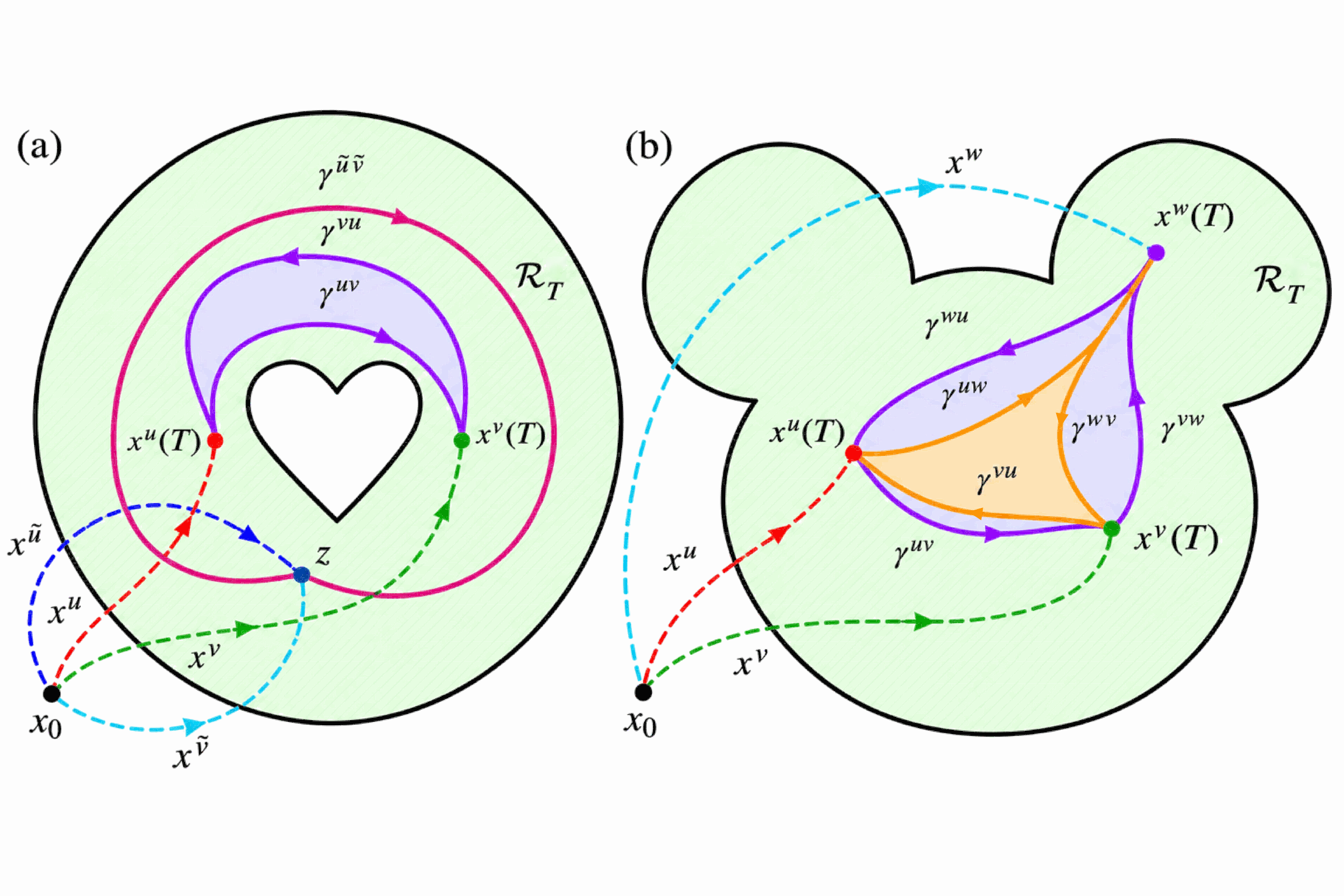}
\caption{Elementary curves and the regions of PRS. Dashed lines represent
trajectories of a control system, and the green shaded
regions sketch the PRSs at time $T$.
(a) A simple contour $\gamma^{uvu}$ (violet)
formed by elementary curves $\gamma^{uv}$
and $\gamma^{vu}$ encloses a reachable region and
cannot surround the hole. In contrast,
the elementary curve $\gamma^{\tilde u\tilde v}$ (pink), with
$x^{\tilde u}(T) = x^{\tilde v}(T) = \mathrm z$ and
$\tilde u \ne \tilde v$, surrounds unreachable points.
(b) The contours $\gamma^{uvwu}$ (violet)
and $\gamma^{uwvu}$ (orange) enclose reachable regions generated by three controls $u, v, w$.}
\label{fig:switching-complex}
\end{figure}

For convenience, we identify the orientation of a curve with the order of letters in its superscript;
with this convention, the concatenation $\gamma^{uv} * \gamma^{vu}$ defines a closed, not necessarily simple, contour $\gamma^{uvu}$ in the PRS. Accordingly, any finite formal word $W \doteq u^0\cdots u^k$, $k \geq 1$, of
admissible controls determines a curve
\(
\gamma^W \doteq
\gamma^{u^0u^1}*\cdots*
\gamma^{u^{k - 1}u^k};
\)
if $W$ is cyclic, that is $u^k = u^0$, \(\gamma^W\) becomes a closed contour. Note, however, that $\gamma^W$ may be closed even when $u^k \neq u^0$; see Example~\ref{ex:bilinear-oscillator} and Figure~\ref{fig:switching-complex}(a).

The construction is generalized to several switching times: taking the same word $W$ and a point in the simplex
\[
\Delta_k(T) \doteq \{\mathbf s \doteq (s_1, \ldots, s_k) \in \R^k \colon
0 \le s_1 \le \cdots \le s_k \le T\},
\] we can design a new control by applying $u^k, \ldots, u^0$ on successive subintervals. Set $s_0 \doteq 0$ and $s_{k + 1} \doteq T$, and consider the map $\sigma^W \colon \Delta_k(T) \to \U_T$,
\begin{equation}\label{eq:word-control}
\sigma^W(\mathbf s)(t) \doteq u^{k - i}(t),
\quad t \in [s_i, s_{i + 1}), \quad i = 0, \ldots, k;
\end{equation}
for a word $W = u$ of length one, we put $\Delta_0(T) = \{0\}$ and $\sigma^W(0) = u$.
Introduce the map $F^W \colon \Delta_k(T) \to \cR_T^\Psi(\mathrm x_0)$ as
\[
F^W \doteq \mathcal E_T \circ \sigma^W, \quad \Delta_k(T)\xrightarrow{\ \sigma^W\ }\U_T
 \xrightarrow{\ \mathcal E_T\ }\cR_T^\Psi(\mathrm x_0),
\]
and set $\mathscr{S}^W  \doteq F^W(\Delta_k(T))$. By construction, $F^W$ defines a (Lipschitz; see Appendix~\ref{app:topology}) parametrization of $\mathscr{S}^W $ by the points of the simplex $ \Delta_k(T)$ and preserves the face relations of the parameter simplex: its vertices correspond to the terminal observations of $u^0, \ldots, u^k$, oriented edges are formed by elementary curves $\gamma^{u^iu^j}$, $i < j$, while $q$-dimensional faces, $0 \leq q < k$, are parametrized by the maps $F^R$ corresponding to subwords $R$ of $W$ of length $q + 1$ (though the images of distinct faces may intersect, coincide or degenerate).

For any family $\mathscr V$ of admissible controls,
we introduce its \emph{simplicial hull}
$\operatorname{simp}(\mathscr V)$ as the smallest
family containing $\mathscr V$ and closed under
the operations $\triangleright_s$, $s \in I$, that is,
$\operatorname{simp}(\mathscr V) \doteq
\bigcup_{k \geq 0}\operatorname{simp}_k(\mathscr V)$,
where $\operatorname{simp}_k(\mathscr V) \doteq
\bigcup_{W \in \mathscr V^{k + 1}}\sigma^W(\Delta_k(T))$.
The image of $\operatorname{simp}_k(\mathscr V)$
under $\mathcal E_T$ is precisely the union of
simplicial images generated by words of length
at most $k + 1$ over $\mathscr V$.
This gives rise to natural \emph{filtrations} of both
the control space and the PRS by the families
$\operatorname{simp}_k(\mathscr V)$ and
$\mathcal E_T(\operatorname{simp}_k(\mathscr V))$,
respectively.

If $\mathscr V$ consists of constant controls such that $\operatorname{co}{\mathscr V} = U$,
$\operatorname{simp}(\mathscr V)$ is weak*
dense in $\U_T$: on partitions with vanishing mesh,
any admissible control can be approximated
by concatenations of elements of $\mathscr V$
preserving its integral on each subinterval;
by continuity of $\mathcal E_T$, the second
filtration then has dense union in the PRS.

\subsection{Information carried by $\mathscr{S}^W $}
\label{subsec:geometry-classification}

Denote $f^{\mathrm u} \doteq f(\cdot, \mathrm u)$, $\mathrm u \in U$, and $L_g\Psi \doteq \D\Psi\, g$ for a smooth VF $g$. The family $\{F^W\}$ for all words $W$ and all sufficiently small $T > 0$ determines the values at $\mathrm x_0$ of all iterated Lie derivatives of $\Psi$ along the VFs $f^{\mathrm u}$, $\mathrm u \in U$. In particular, when $0 \in \operatorname{int}U$, the same is true for the action of the universal enveloping algebra of the base fields $\{f^j\}$ on $\Psi$ at $\mathrm x_0$. Indeed, take $\mathrm u, \mathrm v \in \operatorname{ext} U$, $W = \mathrm u\mathrm v\mathrm u$, $s_1 = s$ and $s_2 = s + r$. Direct computation gives the identity
\[
\begin{aligned}
\left.
\frac{\partial^2 F^W(s, s + r)}
{\partial s\,\partial r}
\right|_{r = 0} =
\D \Psi(x_T^{\mathrm u})
\D \Phi^{\mathrm u}_{s,T}(x_s^{\mathrm u}) \cdot
[f^{\mathrm u}, f^{\mathrm v}](x_s^{\mathrm u}),
\end{aligned}
\]
where $[g, h] \doteq \D h\, g - \D g\, h$ stands for the Lie bracket, or \emph{commutator}, of smooth VFs $g, h$. More generally, writing $F^W$ as a composition of flows for constant controls and differentiating once w.r.t. each of their durations at zero gives $L_{f^{\mathrm u^k}}\cdots L_{f^{\mathrm u^0}}\Psi(\mathrm x_0)$ for $W = \mathrm u^0\cdots\mathrm u^k$~\cite{AgrachevSachkov}.

A more interesting question is what remains beyond this Lie-algebraic structure; the following example shows that, even for arbitrarily small $T > 0$, the exact geometry of $\mathscr{S}^W $ may contain information which cannot be extracted from the expansion of $F^W$ at $T = 0$.
\begin{example}\label{ex:flat-switching}
Consider the system $\dot x_1 = u_1$, $\dot x_2 = u_2 \varphi(x_1)$, with $X = \R^2$, $U = \co\{(1,0), (-1,0), (0,1), (0,-1)\}$, $\mathrm x_0 = (0,0)$, and $\Psi = \mathrm{id}_X$, where $\varphi(r) \doteq \exp(-1 / r^2)$ for $r > 0$ and $\varphi(r) = 0$ otherwise. For $\mathrm u = (1,0)$ and $\mathrm v = (0,1)$, the two elementary curves are  $\gamma^{\mathrm v\mathrm u}(s) = (s, (T - s)\varphi(s))$ and $\gamma^{\mathrm u\mathrm v}(T - s) = (s,0)$. They form a simple closed contour enclosing a region of area $A_T = \int_0^T (T - s)\varphi(s)\dd s > 0$ for any $T > 0$, and $A_T = o(T^N)$ as $T \to 0$, for all $N \in \mathbb N$.
Note that $\varphi(r) > 0$ for each $r > 0$, although $\varphi^{(k)}(0) = 0$ for  $k \ge 0$. For any fixed $\theta \in (0,1)$, the distance between the two elementary curves at $s = \theta T$ equals $(1 - \theta)T \exp(-1 / (\theta^2 T^2))$; it is positive for every $T > 0$, while all its derivatives w.r.t. $T$ vanish at $T = 0$.
Thus, the Taylor expansions of both curves in $T$ coincide,
although $A_T > 0$ for every $T > 0$.

\end{example}

\subsection{The ``zoo'' of elementary curves}

The geometric structure of $\mathscr{S}^W $ can be quite complicated, even at the first levels of its hierarchy, for $d = 2$, $\Psi = \id_X$ and $T$ arbitrarily small: a curve $\gamma^{uv}$ may be injective, closed, self-intersecting even when its endpoints are distinct, or degenerate; the curves $\gamma^{uv}$ and $\gamma^{vu}$ forming an elementary loop $\gamma^{uvu}$ then may have mutual intersections, transverse or not:

\begin{example}\label{ex:elementary-intersections}
Let $X = \R^2$, $U = [0,1]$, $\mathrm x_0 = (0,0)$, and $\Psi = \id_X$.
For $r > 0$, define \(p(r) \doteq \varepsilon e^{-1 / r^2}\sin(1 / r)\) and \(q(r) \doteq \varepsilon e^{-1 / r^2}
       \bigl(\sin(2 / r) + \sin^2(1 / r)\bigr).\) Both functions extend smoothly by zero to $r \leq 0$, with all derivatives
vanishing at the origin. For sufficiently small $\varepsilon > 0$, the map $h(r) \doteq r + p(r)$ has positive derivative $\D h$ on $\R$. The smooth VFs defined by the following expressions then fit Assumption~\textup{(A)}:
\[
 f^0(\mathrm x) \doteq (1,0),\quad
 f^1(\mathrm x) \doteq \left(\frac{1}{\D h(\mathrm x_1)} - 1,
                    \frac{\D q(\mathrm x_1)}{\D h(\mathrm x_1)}\right).
\]

For the constant controls $u \equiv 1$ and $v \equiv 0$, the trajectory
corresponding to $v$ reaches $(s,0)$ at time $s$. On $[s,T]$, the derivatives of $h(x_1(t))$ and
$x_2(t) - q(x_1(t))$ equal $1$ and $0$, respectively. This gives the curve
\[
 \gamma^{uv}(s) = \bigl(h^{-1}(T + p(s)),\,
 q(h^{-1}(T + p(s))) - q(s)\bigr).
\]
Since the map $(a,b) \mapsto (h^{-1}(T + a),q(h^{-1}(T + a)) - b)$
is a diffeomorphism, the intersections and tangencies of
$\gamma^{uv}$ are those of the curve $s \mapsto (p(s),q(s))$.

At $s_k = 1 / (k\pi)$, $k \geq 1$, we have $p(s_k) = q(s_k) = 0$ and
$\D p(s_k) = (-1)^{k + 1}a_k$, $\D q(s_k) = -2a_k$, where
$a_k = \varepsilon e^{-1 / s_k^2} / s_k^2 > 0$. Branches of opposite
parity therefore intersect transversely. Branches of the same
parity are tangent but distinct: using $p$ as a local coordinate
near $s_k$, we obtain the expansion
\(
 q = 2(-1)^k p + \varepsilon^{-1}e^{1 / s_k^2}p^2 + O(p^3).
\)
The quadratic coefficients differ with $k$, and the accumulation
$s_k \to 0$ shows that both configurations occur for every $T > 0$.
The endpoints coincide precisely when $T = s_k$ for some $k$.

\end{example}

\subsection{Algebraic and topological properties of $\mathscr{S}^W $}
\label{subsec:homotopy}

Recall that two continuous maps $G_0, G_1 \colon \mathcal T \to \cR_T^\Psi(\mathrm x_0)$
from a topological space $\mathcal T$ are said to be \emph{homotopic}
(within the PRS) if there exists a continuous map
$H \colon [0, 1] \times \mathcal T \to \cR_T^\Psi(\mathrm x_0)$ with
$H(0, \xi) = G_0(\xi)$ and $H(1, \xi) = G_1(\xi)$ for all $\xi \in \mathcal T$~\cite[Chs.~0--1]{Hatcher2002}.
A map is called \emph{contractible} if it is homotopic to a constant map.

We begin with the following general result.
\begin{proposition}
\label{prop:control-homotopy}
Let Assumption~\textup{(A)} hold and $T > 0$. Given a topological
space $\mathcal T$ and a map $G \colon \mathcal T \to \cR_T^\Psi(\mathrm x_0)$,
suppose that there exists a continuous map $\sigma \colon \mathcal T \to (\U_T, \sigma(L^\infty, L^1))$ with
$G = \mathcal E_T \circ \sigma$. Then $G$ is contractible.
\end{proposition}
The proof rests on the
contractibility of $\U_T$, obtained by progressively replacing
the terminal part of a control by a fixed admissible control, and does not require the convexity of $U$.

Proposition~\ref{prop:control-homotopy} applies, in particular, to the maps
$F^W$ defining $\mathscr{S}^W $: for $k \geq 2$, the restriction of $F^W$ to the boundary of $\Delta_k(T)$ is contractible.
Moreover, every contour $\gamma^W$ determined by a \emph{cyclic} word
is contractible, since the variations defining $\gamma^W$
form a closed path in $\U_T$. Consequently, for $d = 2$, \emph{simple}
contours associated with cyclic words are reachable \emph{together
with their bounded interiors}.

Note, however, that a \emph{single closed} curve
$\gamma^{uv}$ may surround unreachable points if $u \ne v$ have the same terminal observation:

\begin{example}\label{ex:bilinear-oscillator}
Consider the bilinear control oscillator \(\dot x_1 = \pi x_2,\) \(
\dot x_2 = -\pi u \, x_1\), with $U = [0, 1]$, $\mathrm x_0 = (-1, 0)$,
$\Psi = \mathrm{id}_X$, and $T = 2$.
The controls $\mathrm u = 1$ and $\mathrm v = 0$
have the same terminal observation $(-1, 0)$.
Nevertheless, the elementary curve
\[
\gamma^{\mathrm u\mathrm v}(s) = (-\cos(\pi s),-\sin(\pi s)),
\quad 0 \le s \le 2,
\]
traverses the unit circle once but is not
contractible: the origin is
unreachable since the fundamental matrix of this
linear homogeneous system is invertible for every
admissible control; the effect is illustrated by Figure~\ref{fig:switching-complex}(a).
\end{example}

To pass to higher dimensions and treat contours with self-intersections we need a criterion that does not require
computing the contraction itself.
To this end, consider a finite directed graph $\mathscr G$ whose distinct vertices are identified with distinct controls $u^1, \ldots, u^p \in \U_T$, even if their terminal observations coincide. An edge from $u^i$ to $u^j$ corresponds to $\gamma^{u^iu^j}$.
For $d = 2$, each closed walk in $\mathscr G$ defines a contractible contour $\gamma$:
a point $\mathrm z$ must be reachable if every contraction of $\gamma$
passes through $\mathrm z$. We thus seek a quantity that (i)  can be evaluated along $\gamma$, (ii) is invariant under homotopies avoiding
$\mathrm z$, and (iii) vanishes for constant contours; for $d > 2$, the same principle should hold when
closed contours are replaced by closed oriented combinations of the images of $\Delta_{d - 1}(T)$.

Let $d \geq 2$ and consider a finite set $\mathscr W$
of words $W = u^{i_0} \cdots u^{i_{d - 1}}$ formed from the letters
$u^1, \ldots, u^p$ together with the maps
$F^W \colon \Delta_{d - 1}(T) \to \R^d$; for $d = 2$, the words are identified with
the edges of $\mathscr G$. As above, we orient $\Delta_{d - 1}(T)$ by ordering its vertices according to the letters of $W$:
by~\eqref{eq:word-control}, the $j$-th vertex corresponds to the control $u^{i_j}$
applied throughout $[0, T]$. Let $W_{-j}$ denote the word obtained by deleting the $j$-th
letter of $W$, $j = 0, \ldots, d - 1$; observe that the face parametrized by $F^{W_{-j}}$ enters the
oriented boundary with sign $(-1)^j$.

For $d = 2$, the faces are just the endpoints of the edges,
and each arrival at a vertex along a closed walk is
compensated by a departure from this vertex; to formalize
this property for arbitrary $d \geq 2$, we assign
each $W \in \mathscr W$ an unknown coefficient $n_W \in \mathbb{Z}$
and require that the algebraic sum of the coefficients of faces parametrized by the same word $R$ be zero for all words of the form $W_{-j}$, $W \in \mathscr W$:
\begin{equation}\label{eq:incidence}
 \sum_{W \in \mathscr W}
 \sum_{j \colon W_{-j} = R} (-1)^j n_W = 0.
\end{equation}
These equations form a linear system $\mathsf B \mathbf n = 0$
w.r.t. the vector $\mathbf n \doteq (n_W)_{W \in \mathscr W}$,
where $\mathsf B \doteq \mathsf B(\mathscr W)$ denotes the matrix with entries
$\mathsf B_R{}^W \doteq \sum_{j \colon W_{-j} = R} (-1)^j$;
when $d = 2$, $\mathsf B$ is just the incidence matrix of $\mathscr G$, up to zero rows associated with isolated vertices.

We are interested in the reachability of points outside
the already constructed subset of the PRS
\[
 \Gamma_{\mathscr W} \doteq
 \{\mathcal E_T(u^1), \ldots, \mathcal E_T(u^p)\}
 \cup \bigcup_{W \in \mathscr W} F^W(\Delta_{d - 1}(T)).
\]
Let Assumption~\textup{(A)} hold, $\mathsf B \mathbf n = 0$ and
$\mathrm z \in \R^d \setminus \Gamma_{\mathscr W}$.
Put
\[
 \mathcal J^{W, \mathrm z}(\mathbf s) \doteq
 \frac{
 \det \left(F^W - \mathrm z,
 \frac{\partial F^W}{\partial s_{d - 1}}, \ldots,
 \frac{\partial F^W}{\partial s_1}\right)
 }{\norm{F^W - \mathrm z}^d},
\]
where $F^W$ and its derivatives are evaluated at a.a. $\mathbf s$,
and the order of differentiation w.r.t. the switching times
agrees with the orientation of the simplex determined by the order of letters in $W$.
The quantity
\begin{equation}\label{eq:general-index}
 \Ind(\mathbf n, \mathrm z) \doteq
 \frac{1}{|\mathbb S^{d - 1}|}
 \sum_{W \in \mathscr W} n_W
 \int_{\Delta_{d - 1}(T)} \mathcal J^{W, \mathrm z}(\mathbf s)
 \dd \mathbf s
\end{equation}
is called the \emph{index} or winding number of the closed oriented
combination specified by $\mathbf n$ w.r.t. $\mathrm z$;
here, $|\mathbb S^{d - 1}|$ is the area of the unit sphere. When $d = 2$ and $\mathbf n$ represents a closed walk with contour $\gamma$,~\eqref{eq:general-index} reduces
to the classical formula \cite{DeimlingDegree}:
\begin{equation}\label{eq:graph-index}
 \Ind(\mathbf n, \mathrm z) =
 \frac{1}{2\pi}\oint_\gamma
 \frac{(\mathrm y_1 - \mathrm z_1) \dd \mathrm y_2
       - (\mathrm y_2 - \mathrm z_2) \dd \mathrm y_1}
      {\norm{\mathrm y - \mathrm z}^2};
\end{equation}
For a word $W$ of length $d + 1$, the index of the oriented boundary of $F^W$ equals $\deg(F^W, \operatorname{int}\Delta_d(T), \mathrm z)$, the Brouwer degree w.r.t. $\mathrm z$ outside the image of the boundary (with the orientation determined by $W$); see Appendix~\ref{app:topology}.
By linearity of the index w.r.t. $\mathbf n$,
it is enough to compute $\Ind(\mathbf n^j, \cdot )$, $j = 1, \ldots, r$,
where $\mathbf n^1, \ldots, \mathbf n^r$ form a basis of the group
$\{\mathbf n \in \mathbb Z^{|\mathscr W|} \colon \mathsf B\mathbf n = 0\}$,
with $r = |\mathscr W| - \operatorname{rank}\mathsf B$.

\begin{proposition}\label{prop:index}
Let Assumption~\textup{(A)} hold. Then:

\emph{(i)} Let $\mathbf n \in \mathbb Z^{|\mathscr W|}$ be a solution of
$\mathsf B\mathbf n = 0$. The index $\Ind(\mathbf n, \cdot)$ is
integer-valued and constant on each connected component of
$\R^d \setminus \Gamma_{\mathscr W}$, the set
\(
 \Omega_{\mathbf n} \doteq
 \{\mathrm z \in \R^d \setminus \Gamma_{\mathscr W} \colon
 \Ind(\mathbf n, \mathrm z) \ne 0\}
\)
is open and, for any prescribed control $\bar u \in \U_T$, it holds
\begin{equation}\label{eq:ind}
 \overline{\Omega_{\mathbf n}}
 \subseteq
 \bigcup_{W \in \mathscr W, \ n_W \ne 0}
 F^{\bar u W}(\Delta_d(T))
 \subseteq \cR_T^\Psi(\mathrm x_0).
\end{equation}
In particular, for every $\mathrm z \in \Omega_{\mathbf n}$,
the open ball $B_{\rho(\mathrm z)}(\mathrm z)$, $\rho(\mathrm z) \doteq \operatorname{dist}(\mathrm z, \Gamma_{\mathscr W})$, is contained in
the same union. If all $u^i$ are piecewise constant with at most $N$ switches, we can choose $\bar u$ to be constant with a value taken by one of the controls $u^i$. Then every point of $\overline{\Omega_{\mathbf n}}$
is reachable by a control with at most $d(N + 1)$ switches,
taking values in the union of the sets of values of
$u^1, \ldots, u^p$.

\emph{(ii)} The set
\begin{equation}\label{eq:certified}
 \cC(\mathscr W) \doteq \Gamma_{\mathscr W}
 \cup \{\mathrm z \notin \Gamma_{\mathscr W} \colon
 \Ind(\mathbf n^j, \mathrm z) \ne 0\text{ for some }j\}
\end{equation}
is independent of the chosen basis, compact, and contained in
$\cR_T^\Psi(\mathrm x_0)$. If $\mathscr W'$ is a family of words formed
from an extended family of controls containing $u^1, \ldots, u^p$, then
\begin{equation}\label{eq:monotone}
 \mathscr W \subset \mathscr W' \quad \Longrightarrow \quad
 \cC(\mathscr W) \subset \cC(\mathscr W').
\end{equation}
\end{proposition}
Proposition~\ref{prop:index} is one of the main results of this work. The topological index and its use in controllability are classical~\cite{DeimlingDegree,Furi1985Topological,FangWarga1992Index}, but~\eqref{eq:ind} goes beyond a certificate of reachability: it identifies families of controls attaining all points of the certified regions for any $T > 0$, without knowing the boundary of the PRS or imposing structural assumptions of classical bang-bang theorems (cf.~\cite{Sussmann1979}). The maps $F^W$ and their oriented combinations may be degenerate. For piecewise constant controls with at most $N$ switches, the bound $d(N + 1)$ is independent of the number of words forming the cycle. Thus, starting with constant controls, one can explore the geometry of the PRS by constructing increasingly complex cycles, while the search for a control attaining a prescribed point in~\eqref{eq:ind} involves at most $d$ continuous parameters per word.

For $d = 2$, the required basis is formed by the fundamental
cycles associated with any spanning forest of $\mathscr G$,
disregarding orientations of the edges.
Thus, if $\mathscr G$ has $\rm E$ edges,
$\rm P$ vertices and $\rm C$ connected components,
one needs to compute only ${\rm E - P + C}$ indices to construct $\cC(\mathscr W)$. More generally, for any $d \geq 2$, reconstruction of the entire $d$-dimensional regions of the PRS requires computing only the images of $(d - 1)$-dimensional simplices. It is natural to ask whether successive extensions of the family of controls can exhaust the interior of the PRS. The following result establishes the reachability of entire neighborhoods by the index criterion for a class of terminal observations characterized by the Brouwer degree.

Let $u^1, u^2, \ldots$ be a weak* dense family
in $\U_T$; such a family can be extracted from
the simplicial hull of the constant controls
with values in $\operatorname{ext} U$ by
restricting the switching times to rational
multiples of $T$.
Let $\mathscr W_p$ consist of all words of length
$d$ in the first $p$ controls.
By~\eqref{eq:monotone}, the sets
$\cC(\mathscr W_p)$ form a nondecreasing sequence.

\begin{proposition}\label{prop:dense-certification}
Let Assumption~\textup{(A)} hold. Suppose that there exist a compact $d$-dimensional polytope $P \subset \R^d$ and a weak* continuous map $\sigma \colon P \to \U_T$. Let $\mathrm z \notin \mathcal E_T(\sigma(\partial P))$ and suppose that the following relation holds:
\begin{equation}\label{eq:degree-lift}
 \deg(\mathcal E_T \circ \sigma, \operatorname{int}P, \mathrm z) \ne 0.
\end{equation}
Then $\mathrm z \in \operatorname{int}\cC(\mathscr W_p)$ for all sufficiently large $p$.
\end{proposition}

Weak* density of the controls $u^i$ implies, by continuity of $\mathcal E_T$, density of their terminal observations in the PRS. Proposition~\ref{prop:dense-certification} gives a stronger conclusion: under~\eqref{eq:degree-lift}, a whole neighborhood of $\mathrm z$ is reconstructed at a finite stage.

We call $\mathcal E_T(u)$ regular if, for some $h^1, \ldots, h^d \in L^\infty(I;\R^m)$, the controls $u + \sum_{j = 1}^d\alpha_j h^j$ are admissible for all sufficiently small $\boldsymbol\alpha$, and the map $\boldsymbol\alpha \mapsto \mathcal E_T(u + \sum_{j = 1}^d\alpha_j h^j)$ has a nonsingular derivative at zero. By the inverse function theorem,~\eqref{eq:degree-lift} holds at every regular observation. If regular observations are dense in the PRS, then
\begin{equation}\label{eq:dense-certification}
 \overline{\bigcup_{p \geq 1}\operatorname{int}\cC(\mathscr W_p)}
 = \cR_T^\Psi(\mathrm x_0).
\end{equation}
Thus, for any prescribed accuracy in the Hausdorff metric, a finite family of controls determines an inner approximation of the entire PRS by the closures of regions with nonzero index.

\section{Complete reconstruction of the PRS in structural classes}
\label{sec:two}

Let $d \geq 2$.
The next natural question is whether the \emph{entire} PRS can be reconstructed by the family of maps generated by a sufficiently small family $\mathscr{V}$ of \emph{a priori fixed} controls; in our formalism,  this means that the filtration induced by $\mathscr{V}$ reaches the entire PRS at a finite,
preferably low, level. A minimal choice is the set $V \doteq \operatorname{ext} U$ of extreme points of $U$, possibly accompanied by their barycenter
$\bar{\mathrm v} \doteq \frac{1}{|V|}\sum_{\mathrm v \in V}\mathrm v$; we call the collection $\mathscr D \doteq V \cup \{\bar{\mathrm v}\}$
the \emph{canonical dictionary}.

\begin{example}\label{ex:dictionary-incomplete}
Consider the system $\dot x_1 = 1$, $\dot x_2 = u$, $\dot x_3 = u\cos(2\pi x_1)$, with $\mathrm x_0 = 0$, $U = [-1, 1]$, $T = 1$ and $\Psi(\mathrm x) = (\mathrm x_2, \mathrm x_3)$. The canonical dictionary is $\mathscr D = \{-1, 0, 1\}$. For $\mathrm u, \mathrm v \in \mathscr D$, the elementary curves are given by the formula:
\[
 \gamma^{\mathrm u\mathrm v}(s) = \left(\mathrm u + (\mathrm v - \mathrm u)s,\,
 \frac{(\mathrm v - \mathrm u)\sin(2\pi s)}{2\pi}\right).
\]
The only point of these curves on the line $\mathrm z_1 = 0$ is the origin. Hence, the index of any cycle formed by these curves vanishes on the ray $\mathrm z_1 = 0$, $\mathrm z_2 > 0$. On the other hand, the control $u(t) = \operatorname{sign}\cos(2\pi t)$ attains $(0, 2 / \pi)$. The PRS is convex and contains a neighborhood of the origin: the controls $u(t) = a + b\cos(2\pi t)$, $|a| + |b| < 1$, attain $(a, b / 2)$. Consequently, the open segment joining $(0, 0)$ and $(0, 2 / \pi)$ lies in the interior of the PRS but is missed by the index criterion applied to words of length two over $\mathscr D$.
\end{example}

The question is therefore which structural properties of the dynamics and the observable permit complete reconstruction from words of length $d$ over the canonical dictionary.

We first establish a general criterion for complete reconstruction of the PRS for an arbitrary $T > 0$ and then propose sufficient conditions in terms of Lie brackets of the VFs in~\eqref{eq:system}, applicable to sufficiently small $T$. For linear systems with scalar controls, related results
are known from the theory of Chebyshev measures
\cite{CerfMariconda1997}; for nonlinear systems, bounds on the number
of switches and the structure of small-time reachable sets have
been studied in \cite{Sussmann1979,KrenerSchattler1989,SchattlerMulti1989};
see also \cite[Theorem~11]{Hajek1991}.

By~\eqref{eq:certified}, we have $\cC(\mathscr W) \subset \cR_T^\Psi(\mathrm x_0)$; to establish the reverse
inclusion, we will study the distribution of terminal observations of controls
from a dense subset of $\U_T$ among the connected components of
$\R^d \setminus \Gamma_{\mathscr W}$. Abbreviate $\Gamma \doteq \Gamma_{\mathscr W}$,
and denote by $\mathcal B$ the union
of the sets $\sigma^W(\Delta_{d - 1}(T))$, $W \in \mathscr W$, and
$\{u^1, \ldots, u^p\}$, so that $\Gamma = \mathcal E_T(\mathcal B)$. Put
\[
\mathcal A \doteq \{(1 - \varepsilon)u + \varepsilon \bar{\mathrm v}
 \colon u \in \U_T, \ \varepsilon \in (0,1)\}.
\]
The set $\mathcal A$ is convex and dense in $\U_T$; hence,
$\cR_T^\Psi(\mathrm x_0) = \overline{\mathcal E_T(\mathcal A)}$. If the constant control $\bar{\mathrm v}$ belongs to $\mathcal B$, then $\mathcal E_T(\bar{\mathrm v}) \in \mathcal E_T(\mathcal A) \cap \Gamma$.

\begin{lemma}\label{prop:complete-index}
Let Assumption~\textup{(A)} hold, $\mathsf B\mathbf n = 0$ and
$\Ind(\mathbf n, \cdot ) \not \equiv 0$ on $\R^d \setminus \Gamma$.
If $\mathcal E_T(\mathcal A) \setminus \Gamma$ is connected, then
\begin{equation}\label{eq:complete-index}
 \cR_T^\Psi(\mathrm x_0) = \Gamma \cup
 \{\mathrm z \notin \Gamma \colon \Ind(\mathbf n, \mathrm z) \ne 0\}.
\end{equation}
\end{lemma}

The last hypothesis of Lemma~\ref{prop:complete-index} holds, in particular,
if $\mathcal E_T(\mathcal A) \cap \Gamma = \emptyset$.
To verify this condition, we use the increment formula~\cite{sbornik}:
\begin{equation}\label{eq:terminal-increment}
 \mathcal E_T(v) - \mathcal E_T(u) =
 \int_0^T q^{uv}(t)(v - u)(t)\dd t,
\end{equation}
where $q^{uv}(t) \in \R^{d \times m}$ denotes the matrix with columns
\(\bigl(\D(\Psi \circ \Phi^u_{t, T})f^j\big)(x^{v}(t))\), $j = 1, \ldots, m$.
By Assumption~\textup{(A)}, the map
$(u, v) \mapsto q^{uv}$ is continuous on
$\U_T \times \U_T$ in the product topology, with values in
$C([0, T];\R^{d \times m})$ endowed with the uniform norm. Note that formula~\eqref{eq:terminal-increment} remains valid when $q^{uv}$ is replaced by the averaged map
\begin{equation}\label{eq:averaged-q}
 \overline q^{uv}\! \doteq \!
 \int_0^1 \!\!\!q^{u_\theta\,u_\theta}\dd\theta, \ \
 u_\theta \doteq (1 - \theta)u + \theta v, \ \ \theta \in [0,1];
\end{equation}
both representations will be used in Proposition~\ref{prop:scalar-cheb},
and the latter also in the proof of
Proposition~\ref{thm:extreme-reconstruction} (Appendix~\ref{app:structural}).

By~\eqref{eq:terminal-increment}, the condition
$\mathcal E_T(\mathcal A) \cap \Gamma = \emptyset$ holds if,
for every pair $(u, v) \in \mathcal B \times \mathcal A$,
there exists $\lambda \doteq \lambda^{u, v} \in \R^d$ satisfying the relations:
\begin{equation}\label{eq:pairwise-max}
 \langle \lambda, q^{uv}(t)u(t)\rangle =
 \max_{\mathrm v \in V}\langle \lambda, q^{uv}(t)\mathrm v\rangle
\end{equation}
at a.a. $t$, and
\begin{equation}\label{eq:pairwise-strict}
 \int_0^T \langle \lambda, q^{uv}(t)(u(t) - \bar{\mathrm v})\rangle \dd t > 0.
\end{equation}
Indeed, taking $v = (1 - \varepsilon)w + \varepsilon\bar{\mathrm v}$,
$w \in \U_T$, $0 < \varepsilon < 1$, we obtain from
\eqref{eq:terminal-increment}, \eqref{eq:pairwise-max}
and~\eqref{eq:pairwise-strict} that
$\langle \lambda, \mathcal E_T(v) - \mathcal E_T(u)\rangle < 0$.

Below, we recover $\mathcal B$ from controls with values in
$\mathscr D$ having at most $d - 1$ switches.

\subsection{Scalar controls}

Let $m = 1$ and $U = [-1, 1]$ (after an affine reparametrization of a nondegenerate control interval), and consider two words of length $d + 1$,
\(
 W_1 \doteq 1\,{-1}\, 1\,{-1}\cdots\) and $W_2 \doteq {-1}\, 1\,{-1}\, 1\cdots$.
Put $\mathcal B_i \doteq \sigma^{W_i}(\Delta_d(T))$, $i = 1, 2$,
and $\mathcal B \doteq \mathcal B_1 \cap \mathcal B_2$;
thus, $\mathcal B$ consists of controls with values in $\{-1, 1\}$
and at most $d - 1$ switches. Since $(v - u)u \leq 0$ a.e.
for $u \in \mathcal B$ and $v \in \U_T$, the difference
$v - u$ changes sign at most $d - 1$ times. The classical
separation property of Chebyshev systems \cite{CerfMariconda1997}
then suggests the following condition on the coefficient of
\eqref{eq:terminal-increment}:
\begin{equation}\label{eq:cheb}
 \det(q(t_1), \ldots, q(t_d)) \ne 0,
 \quad 0 < t_1 < \cdots < t_d < T,
\end{equation}
where $q \in C([0, T];\R^d)$. If~\eqref{eq:cheb} holds for
$q = q^{uv}$, $u \in \mathcal B$, $v \in \U_T$, then
$\mathcal E_T(v) = \mathcal E_T(u)$ implies $v = u$.
Alternatively, one can establish~\eqref{eq:complete-index}
by imposing~\eqref{eq:cheb} on $q^{uu}$ alone;
unlike the condition on $q^{uv}$, this condition allows for multiple
representations of a point of the PRS.

\begin{proposition}\label{prop:scalar-cheb}
Let $\mathcal E_T$ admit representation~\eqref{eq:terminal-increment}, with $(u, v) \mapsto q^{uv}$ continuous from $\U_T \times \U_T$ (with the product topology) to $C([0, T];\R^d)$, and put $q^u \doteq q^{uu}$. Consider the following two conditions:
\emph{(i)} $q^u$ satisfies condition~\eqref{eq:cheb} for all $u \in \U_T$;
\emph{(ii)} $q^{uv}$ (or $\overline q^{uv}$) satisfies~\eqref{eq:cheb} for all $u \in \mathcal B$ and $v \in \U_T$, $v \ne u$. Under either of them,
\begin{equation}\label{eq:cheb-reach}
 \cR_T^\Psi(\mathrm x_0) = F^{W_1}(\Delta_d(T))
 = F^{W_2}(\Delta_d(T));
\end{equation}
formula~\eqref{eq:complete-index} holds with
$\Gamma = \mathcal E_T(\mathcal B)$ and $\mathbf n$ given by the
oriented boundary of either parameter simplex in~\eqref{eq:cheb-reach}.

Moreover, under \emph{(i)}, $|\Ind(\mathbf n, \mathrm z)|$ equals the number of controls in $\mathcal B_i$ attaining $\mathrm z \notin \Gamma$, for the boundary of the $i$-th simplex. Under \emph{(ii)}, $\Gamma = \partial \cR_T^\Psi(\mathrm x_0)$,
$|\Ind(\mathbf n, \cdot )| = 1$ in the interior of the PRS, and every
boundary point has a unique preimage in $\U_T$.

Finally, if~\eqref{eq:cheb} also holds for $q^{uv}$ or $\overline q^{uv}$ with distinct $u, v \in \mathcal B_i$,
$i = 1, 2$, the PRS is homeomorphic to the closed $d$-ball and
$\mathcal E_T$ is injective on each $\mathcal B_i$.
\end{proposition}

For the boundary of $\Delta_d(T)$ in~\eqref{eq:cheb-reach}, only $(W_i)_{-0}$ and $(W_i)_{-d}$ contribute to~\eqref{eq:general-index}: the other faces are parametrized by words in which two consecutive controls coincide, so their images have dimension at most $d - 2$.
Under the hypotheses of Proposition~\ref{prop:scalar-cheb},
$d$ switches are necessary at a.a. points of the PRS
if the controls take values in $\{-1, 1\}$: the observations of controls with fewer
switches form a set of Lebesgue measure zero.
When the terminal map is affine and $q^{uv}$ is independent of the two
controls, the representation~\eqref{eq:cheb-reach} and uniqueness
are classical \cite[Theorems~5.1, 5.4 and Corollaries~5.2--5.3]{CerfMariconda1997}. Note, however, that under condition \emph{(i)},
the representations in~\eqref{eq:cheb-reach}
need not be unique, and the PRS need not be simply
connected, as illustrated by Example~\ref{ex:scalar-nonlinear-observation}.

\begin{example}\label{ex:scalar-nonlinear-observation}
Consider the double integrator $\dot x_1 = u$, $\dot x_2 = x_1$, with $\mathrm x_0 = 0$, $U = [-1, 1]$, $T = 1$ and the observable
$\Psi(\mathrm x) \doteq (2 + \mathrm x_1)(\cos(6\pi \mathrm x_2), \sin(6\pi \mathrm x_2))$.
Since $q^u(t) = \D \Psi(x_T^u)(1, 1 - t)^\top$ and $\D \Psi(x_T^u)$ is
invertible,~\eqref{eq:cheb} holds. The terminal point corresponding to the word $W = 1 - 1\, 1$ and switching times $s_1 = s$, $s_2 = s + 1 / 2$, $s \in [0, 1 / 2]$, is $(0, s - 1 / 4)$. Its observations cover the circle of radius $2$,
whereas the origin is unreachable. Moreover, $s = 1 / 12$ and $s = 5 / 12$
give the same observation $(-2, 0)$.
\end{example}

For small $T$, \eqref{eq:cheb} can be verified by Lie bracket conditions related to classical bang-bang theorems \cite{Sussmann1979,Vakhrameev1994}.
Denoting $g^0 \doteq f^1$ and $g^{j + 1} \doteq [f^0, g^j]$, assume that
\begin{equation}\label{eq:scalar-ad}
 \det \bigl(\D \Psi(\mathrm x_0)g^j(\mathrm x_0)\bigr)_{j = 0}^{d - 1}
 \ne 0
\end{equation}
and that there are smooth functions $c_i^j \colon \mathcal O \to \R$,
defined on a neighborhood $\mathcal O$ of $\mathrm x_0$ and satisfying the relations:
\begin{equation}\label{eq:scalar-triangular}
 \begin{aligned}
 [f^1, g^j] = \sum_{i = 0}^{j + 1} c_i^j g^i, \quad
 1 + \mathrm u c_{j + 1}^j > 0, \quad \mathrm u \in U,
 \end{aligned}
\end{equation}
for $j = 0, \ldots, d - 2$ on $\mathcal O$. Estimating the number of zeros of the first component of a solution to a triangular linear system \cite{Dmitruk1992}, one can show that \eqref{eq:scalar-ad} and~\eqref{eq:scalar-triangular} imply condition \emph{(i)} of Proposition~\ref{prop:scalar-cheb}
for sufficiently small $T$. In particular,
if $[f^1, g^j] \equiv 0$ on $\mathcal O$, $j = 0, \ldots, d - 2$, then~\eqref{eq:scalar-triangular}
holds, and~\eqref{eq:scalar-ad} even implies~\eqref{eq:cheb}
for $\overline q^{uv}$ for all pairs of controls and sufficiently
small $T$ (see Appendix~\ref{app:structural}).
Under this additional assumption, the PRS is homeomorphic to the closed $d$-ball and its
boundary points have unique preimages in $\U_T$, while every
interior point has a unique preimage in each $\mathcal B_i$. For $d = 2$,
$[f^1, g^0] = 0$ automatically, and~\eqref{eq:scalar-ad} reduces to
\begin{equation}\label{eq:scalar-bracket}
 \det \bigl(\D \Psi(\mathrm x_0) f^1(\mathrm x_0),
 \D \Psi(\mathrm x_0)[f^0, f^1](\mathrm x_0)\bigr) \ne 0.
\end{equation}

\begin{example}\label{ex:scalar-system}
Let $X = \R^d$, $U = [-1,1]$, $\Psi = \id_X$,
and $\dot x_1 = u,$ $\dot x_2 = \tanh x_1$,
$\dot x_j = x_{j - 1}$, $j = 3,\ldots,d.
$
For the coordinate vectors $e^j$, we have
$g^0 = e^1$ and $g^j(\mathrm x) = (-1)^j
(1 - \tanh^2\mathrm x_1)e^{j + 1}$,
for $j = 1,\ldots,d - 1$. Moreover,
$[f^1,g^0] = 0$ and
$[f^1,g^j] = -2\tanh\mathrm x_1\,g^j$
for $j \geq 1$.
Hence \eqref{eq:scalar-ad} and
\eqref{eq:scalar-triangular} hold at every
$\mathrm x_0 \in X$.
Proposition~\ref{prop:scalar-cheb}
therefore applies for sufficiently small $T$.
\end{example}

For $\mathrm u, \mathrm v \in U$, put $a^{\mathrm u} \doteq \D \Psi(\mathrm x_0)f^{\mathrm u}(\mathrm x_0)$ and $b^{\mathrm u\mathrm v} \doteq \D \Psi(\mathrm x_0)[f^{\mathrm u}, f^{\mathrm v}](\mathrm x_0)$.
For $d = 2$, put
\begin{equation}\label{eq:extreme-kappa}
 \kappa^{\mathrm u\mathrm v} \doteq
 \det(a^{\mathrm v} - a^{\mathrm u}, b^{\mathrm u\mathrm v}).
\end{equation}
By~\eqref{eq:extreme-kappa}, $\kappa^{\mathrm u\mathrm v} \ne 0$ is precisely condition~\eqref{eq:scalar-bracket} for the VFs $f^{\mathrm u}$
and $f^{\mathrm v} - f^{\mathrm u}$. Hence, for sufficiently small $T$,
$\gamma^{\mathrm u\mathrm v}$ and $\gamma^{\mathrm v\mathrm u}$
form a simple contour bounding the PRS for the control set
$[\mathrm u, \mathrm v]$. Uniformly w.r.t. $s \in [0, T]$,
\[
 \begin{aligned}
 &\gamma^{\mathrm u\mathrm v}(s)
 = \Psi(\mathrm x_0) + (T - s)a^{\mathrm u} + sa^{\mathrm v}
 + O(T^2), \\
 &\gamma^{\mathrm u\mathrm v}(s) - \gamma^{\mathrm v\mathrm u}(T - s)
 = -s(T - s)\bigl(b^{\mathrm u\mathrm v} + O(T)\bigr).
 \end{aligned}
\]
The area $A_T$ of the PRS is thus given by (see Appendix~\ref{app:structural})
\begin{equation}\label{eq:short-area}
 A_T = |\kappa^{\mathrm u\mathrm v}|T^3 / 6 + O(T^4).
\end{equation}

For scalar controls, the failure of~\eqref{eq:scalar-bracket}
need not preclude exact reconstruction. Let $U = [-1, 1]$, $\Psi = (\xi, \eta)$ and $\Psi(\mathrm x_0) = 0$.
Indeed, suppose that the following identities hold:
\begin{equation}\label{eq:factor}
 \begin{aligned}
 \D \xi \, f^j = h^j(\xi), \ j = 0, 1, \ \
 \D \eta \, f^0 = g(\xi), \ \ \D \eta \, f^1 = 0
 \end{aligned}
\end{equation}
for smooth $h^0, h^1, g \colon \R \to \R$. Then
$r \doteq \xi \circ x^u$ and $y \doteq \eta \circ x^u$ evolve by
\begin{equation}\label{eq:reduced}
 \dot r = h^0(r) + u h^1(r), \quad \dot y = g(r), \quad r(0) = y(0) = 0.
\end{equation}
Let $r_ \pm$ solve the first equation for $u \equiv \pm 1$, and put
$I_T \doteq [\min_{[0, T]}r_-, \max_{[0, T]}r_+]$. If $h^1 > 0$ on $I_T$,
the change of variable $\rho = H(r)$,
\(H(r) \doteq \int_0^r\frac{\dd s}{h^1(s)}\)
gives
$\dot \rho = h_H(\rho) + u$, $\dot y = g_H(\rho)$, where
$h_H \doteq (h^0 / h^1) \circ H^{-1}$ and
$g_H \doteq g \circ H^{-1}$ on $J_T \doteq H(I_T)$.
Solutions of a scalar differential equation preserve the order of their initial values under ordered control inputs (cf.~\cite[p.~96]{Walter1998}). As we show in Appendix~\ref{app:structural}, this property allows one to reconstruct the entire PRS for every $T$ with $h^1 > 0$ on $I_T$: \emph{(i)} from $\gamma^{-1\, 1}, \gamma^{1\,-1}$ if $g$ is monotone
on $I_T$; \emph{(ii)} from $\gamma^{-1\, 1}, \gamma^{1\,-1}, \gamma^{-1\, 0},
\gamma^{1\, 0}$ if $J_T$ is symmetric w.r.t. $0$, $h_H$ is odd on $J_T$,
$g_H$ is even on $J_T$ and monotone on $J_T \cap [0, \infty)$.

By Proposition~\ref{prop:index}, in either case every point
of the PRS can be reached by a control with at most two switches. Under~\eqref{eq:factor}, the expression in~\eqref{eq:scalar-bracket}
is $-(h^1(0))^2\D g(0)$, so (i) includes degenerate cases, e.g.,
$g(r) = r - \arctan r$. In (ii), $\D g(0) = 0$, and the additional control value $0$ may be indispensable (see Example~\ref{ex:quadratic-observation}). In particular, (ii) holds if $h^0$ is odd, $h^1$ is even and positive, and $g$ is even on $I_T$ and monotone on $I_T \cap [0, \infty)$.

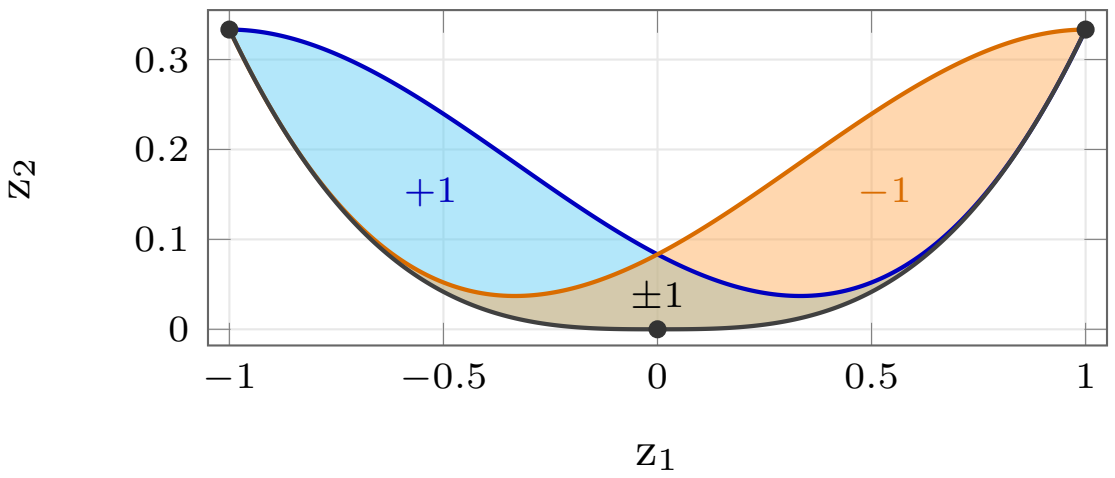
\begin{figure}[t]
 \centering
 \begin{tikzpicture}
 \begin{axis}[
 width=.85\columnwidth,height=3.8cm,
 xmin=-1.05,xmax=1.05,ymin=-.018,ymax=.355,
 xlabel={$\mathrm z_1$},ylabel={$\mathrm z_2$},
 xtick={-1,-.5,0,.5,1},ytick={0,.1,.2,.3},
 grid=major,grid style={black!9},axis line style={black!60},
 tick label style={font=\scriptsize},label style={font=\small},
 scaled ticks=false,clip=true]
 \addplot[name path=upperPlus,draw=none,domain=-1:1,samples=201]
 {(1+x)^3/12-x^3/3};
 \addplot[name path=upperMinus,draw=none,domain=-1:1,samples=201]
 {(1-x)^3/12+x^3/3};
 \addplot[name path=lower,draw=none,domain=-1:1,samples=201]
 {abs(x)^3/3};
 \addplot[fill=cyan!55,fill opacity=.45,draw=none]
 fill between[of=upperMinus and lower];
 \addplot[fill=orange!70,fill opacity=.45,draw=none]
 fill between[of=upperPlus and lower];
 \addplot[thick,blue!75!black,domain=-1:1,samples=201]
 {(1-x)^3/12+x^3/3};
 \addplot[thick,orange!85!black,domain=-1:1,samples=201]
 {(1+x)^3/12-x^3/3};
 \addplot[thick,black!75,domain=-1:1,samples=201]{abs(x)^3/3};
 \addplot[only marks,mark=*,mark size=1.5pt,black!80]
 coordinates {(-1,.333333333) (0,0) (1,.333333333)};
 \node[font=\scriptsize,blue!75!black] at (axis cs:-.53,.152) {$+1$};
 \node[font=\scriptsize,orange!85!black] at (axis cs:.53,.152) {$-1$};
 \node[font=\scriptsize] at (axis cs:0,.036) {$ \pm 1$};
 \end{axis}
 \end{tikzpicture}
 \caption{Reconstruction for $g(r) = r^2$, $T = 1$. The contours containing
 $\gamma^{1\,-1}$ (blue) and $\gamma^{-1\, 1}$ (orange), respectively,
 are closed by $\gamma^{-1\, 0}$ and $\gamma^{1\, 0}$ (black).
 The numbers indicate their indices.}
 \label{fig:graph-cycles}
\end{figure}

\begin{example}\label{ex:quadratic-observation}
Let $h^0 \equiv 0$, $h^1 \equiv 1$ and $g(r) \doteq r^2$. The dynamics~\eqref{eq:reduced}
arise, for instance, under the observation $\xi(\mathrm x) = \mathrm x_1$,
$\eta(\mathrm x) = \mathrm x_4 - \mathrm x_1\mathrm x_3 + \mathrm x_1^2\mathrm x_2 / 2$
of the system $\dot x_1 = u$, $\dot x_2 = 2$, $\dot x_3 = ux_2$,
$\dot x_4 = ux_3$, with $\mathrm x_0 = 0$. The VFs are affine. The PRS is defined by $|\mathrm z_1| \leq T$ and
\[
 |\mathrm z_1|^3 / 3 \leq \mathrm z_2 \leq
 (T + |\mathrm z_1|)^3 / 12 - |\mathrm z_1|^3 / 3.
\]
Only $u \equiv 0$ attains the origin, since
\(\int_0^T r^2(t)\dd t = 0\)
implies $r \equiv 0$. Figure~\ref{fig:graph-cycles} shows the two contours.
\end{example}

\subsection{Vector controls}
For vector controls, we construct $\mathcal B$ from the facets of the polytope
\(
 Z \doteq \co \{a^{\mathrm v} \colon \mathrm v \in V\}.
\)
Assume that $\operatorname{int}Z \ne \emptyset$.
For a facet $G$, write $U_G \doteq \{\mathrm u \in U \colon a^{\mathrm u} \in G\}$
and denote by $\nu_G$ the outer unit normal to $G$. Let $\mathrm u \mapsto a^{\mathrm u}$ be a bijection on $U_G$, and suppose that $U_G$ is a product of simplices, namely,
\begin{equation}\label{eq:product-face}
 U_G = \mathrm v_G + \sum_{k = 1}^r \co \{h^{k,0}, \ldots, h^{k,p_k}\},
 \quad h^{k,0} = 0,
\end{equation}
where $\sum_k p_k = d - 1$ and the vectors $h^{k,i} \in \R^m$, $i = 1, \ldots, p_k$,
$k = 1, \ldots, r$, are linearly independent. Any value $\mathrm u \in U_G$
is uniquely represented in the form
\[
 \mathrm u = \mathrm v_G + \sum_{k = 1}^r\sum_{i = 0}^{p_k}\alpha_i^k h^{k,i},
 \quad \alpha_i^k \geq 0, \quad \sum_{i = 0}^{p_k}\alpha_i^k = 1.
\]
Define the map $u_G \colon G \to \U_T$ by $u_G(a^{\mathrm u}) \doteq \mathrm v_G + \sum_{k = 1}^r\zeta^k$, where $\zeta^k$ takes the values $h^{k,0}, \ldots, h^{k,p_k}$ on successive intervals of lengths $T\alpha_0^k, \ldots, T\alpha_{p_k}^k$. This control takes values in $V$ and has at most $d - 1$ switches, while the possible orders of the switching times of $\zeta^1, \ldots, \zeta^r$ triangulate $G$; on each simplex, $u_G$ is parametrized by~\eqref{eq:word-control} for a word $W$ of length $d$.

\begin{proposition}\label{thm:extreme-reconstruction}
Let Assumption~\textup{(A)} hold and $\operatorname{int}Z \ne \emptyset$. Suppose that, for each facet $G$, \eqref{eq:product-face} holds and $\mathrm u \mapsto a^{\mathrm u}$ is injective on $U_G$. Suppose the vertices of each factor can be ordered to satisfy the inequalities:
\begin{equation}\label{eq:facet-brackets}
 \langle \nu_G, \D \Psi(\mathrm x_0)[f^{\mathrm v}, g^{k,i}](\mathrm x_0)\rangle > 0
\end{equation}
for all $\mathrm v \in \operatorname{ext}U_G$, $i = 1, \ldots, p_k$,
$k = 1, \ldots, r$, where
$g^{k,i} \doteq f^{\mathrm v_G + h^{k,i}} - f^{\mathrm v_G + h^{k,i - 1}}$,
and the orders induce the same triangulations and ordered words on
common faces of the facets (in particular, the maps $u_G$ agree there). Then, for sufficiently small $T$, the following identity holds:
\(
 \partial \cR_T^\Psi(\mathrm x_0) = \bigcup_G\mathcal E_T(u_G(G)).
\)
The index of the surface oriented outward equals $1$ in the interior
of the PRS and $0$ outside it. The PRS is homeomorphic to the closed
$d$-ball; every point of its boundary is attained by a unique
control in $\U_T$, and every point of the PRS is attained by a control
with values in $V$ and at most $d$ switches.
\end{proposition}
Unlike in~\cite{KrenerSchattler1989,SchattlerMulti1989},
the dynamics of the observed variables in this result may depend on unobserved components of the state.

Notice that the inequalities~\eqref{eq:facet-brackets} involve only the VFs, their first derivatives and $\D \Psi$ at $\mathrm x_0$.
Moreover, the assertion of Proposition~\ref{thm:extreme-reconstruction}
remains valid under small $C^1$ perturbations of the VFs preserving
its hypotheses on the polytopes $U_G$ and the maps $u_G$. In both structural classes, the least $k$ such that
$\mathcal E_T(\operatorname{simp}_k(\mathscr D)) = \cR_T^\Psi(\mathrm x_0)$
is $d$, also with $\mathscr D$ replaced by $V$:
for any finite set of control values, the images of words
of length at most $d$ have zero $\mathcal L^d$-measure.

If every $U_G$ is a simplex with vertices $\mathrm v^0, \ldots, \mathrm v^{d - 1}$ ordered as in~\eqref{eq:facet-brackets}, one word $W_G \doteq \mathrm v^{d - 1}\cdots\mathrm v^0$ per facet is enough to describe the boundary of the PRS. Using the notation $b^{\mathrm u\mathrm v}$ introduced above, the same condition reads $\langle\nu_G,b^{\mathrm v^i\mathrm v^{j + 1}} - b^{\mathrm v^i\mathrm v^j}\rangle > 0$ for $0 \leq i < d$ and $0 \leq j < d - 1$.
For $d = 2$, compatibility is automatic, and~\eqref{eq:product-face}, \eqref{eq:facet-brackets} reduce to
\begin{equation}\label{eq:edge-pair}
 \{\mathrm v \in V \colon a^{\mathrm v} \in G\}
 = \{\mathrm v_G, \mathrm w_G\}, \quad
 \kappa^{\mathrm v_G\mathrm w_G} \neq 0,
\end{equation}
for each edge $G$ of $Z$, where $a^{\mathrm v_G}$ and $a^{\mathrm w_G}$
are supposed to be distinct. Under~\eqref{eq:edge-pair}, if $a^{\mathrm v}$ precedes $a^{\mathrm w}$
counterclockwise on $\partial Z$, the boundary curve is $\gamma^{\mathrm v\mathrm w}$ for $\kappa^{\mathrm v\mathrm w} > 0$
and $\gamma^{\mathrm w\mathrm v}$ otherwise, reversing its orientation in the latter case.

Let $U = [-1, 1]^m$, $m \geq d$, and put $a^j \doteq \D \Psi(\mathrm x_0)f^j(\mathrm x_0)$, $j = 0, \ldots, m$. Then $Z = a^0 + \sum_{j = 1}^m[-a^j, a^j]$. If every $d$ of $a^1, \ldots, a^m$ are linearly independent, precisely $d - 1$ components of $\mathrm u \in U_G$ are free, with indices $I_G \doteq \{i \colon \langle \nu_G, a^i\rangle = 0\}$; the others equal $\operatorname{sign}\langle \nu_G, a^j\rangle$.
For each $i \in I_G$, it is enough that the numbers
\begin{equation}\label{eq:box-bracket-general}
 \langle \nu_G, \D \Psi(\mathrm x_0)[f^{\mathrm v}, f^i](\mathrm x_0)\rangle,
 \quad \mathrm v \in \operatorname{ext}U_G,
\end{equation}
are either all positive or all negative. In the first case, the $i$-th component
switches from $-1$ to $1$, and vice versa in the opposite case.
Provided that the orders agree on common faces, we obtain $2\binom{m}{d - 1}$ maps on $[0, T]^{d - 1}$,
one per facet (each can be represented by $(d - 1)!$ maps $F^W$).
For $d = 2$, putting $\varepsilon_j^i \doteq \operatorname{sign}\det(a^i, a^j)$,
$j \ne i$, we reduce~\eqref{eq:box-bracket-general} to
\begin{equation}\label{eq:box-bracket}
 \det \left(a^i, \D \Psi(\mathrm x_0)
 \left[f^0 \pm \sum_{j \ne i}\varepsilon_j^i f^j, f^i\right]
 (\mathrm x_0)\right) \ne 0
\end{equation}
for $i = 1, \ldots, m$ and both signs. If $f^0 \equiv 0$, one can take either sign in~\eqref{eq:box-bracket}.
Thus, exact reconstruction of the nonlinear PRS requires only $2m$ elementary curves, although $U$ has $2^m$ vertices.

For $f^0 \equiv 0$ and $f^j = \rho b^j$, with constant vectors $b^j$
and smooth $\rho > 0$ with bounded derivative,
the expression in~\eqref{eq:box-bracket-general} equals
$-c_G\D \rho(\mathrm x_0)b^i$, where $c_G > 0$ is the value of
$\langle \nu_G, \cdot \rangle$ on $G$. If every $d$ of
$a^1, \ldots, a^m$ are linearly independent and
$\D \rho(\mathrm x_0)b^i \ne 0$, $i = 1, \ldots, m$,
Proposition~\ref{thm:extreme-reconstruction} applies:
the orders of the free components are independent of $G$.

\begin{figure}[t]
 \centering
 \includegraphics[width=.395\columnwidth]{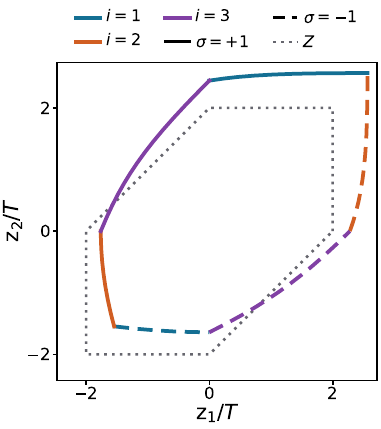}
 \caption{Elementary curves for the system in Example~\ref{ex:vector-hidden} ($\delta = 1 / 2$, $T = 0.18$). Colors indicate control components $i$, and line style distinguishes $\sigma = +1$ (solid) from $\sigma = -1$ (dashed). The dotted hexagon is $Z$; the observation coordinates are divided by $T$.}
 \label{fig:vector-six}
\end{figure}

\begin{example}\label{ex:vector-hidden}
Let $X = \R^3$, $U = [-1,1]^3$, $\mathrm x_0 = 0$, $\Psi(\mathrm x) = (\mathrm x_1,\mathrm x_2)$,  $f^0 \equiv 0$, and $f^j(\mathrm x) \doteq \rho(\mathrm x_3)b^j$, where
\(b^1 \doteq (1,0,1)^\top\), \(b^2 \doteq (0,1,2)^\top,\)
\(b^3 \doteq (1,1,4)^\top,\) and \(\rho(z) \doteq 1 + \delta\tanh z\) with $0 < \delta < 1$. The vectors $a^1 = (1,0)$, $a^2 = (0,1)$, and $a^3 = (1,1)$ are pairwise independent. The polytope $Z$ is therefore a hexagon. For every facet $G$ with free component $i$, and any $\mathrm v \in \operatorname{ext}U_G$, we have
\[
 \langle\nu_G,\D\Psi(0)[f^{\mathrm v},f^i](0)\rangle
 = -\delta c_i c_G < 0,
\]
where $(c_1,c_2,c_3) = (1,2,4)$ and $c_G > 0$ is the support value of $G$. Thus, condition~\eqref{eq:box-bracket-general} holds on all facets.

Let $e^i$ be the coordinate vectors of $\R^3$, and use the signs $\varepsilon_j^i$ introduced above. Put
\[
 \begin{aligned}
 \mathrm v^{i,\sigma} \doteq e^i + \sigma\sum_{j \ne i}\varepsilon_j^i e^j,\
 \mathrm w^{i,\sigma} \doteq -e^i + \sigma\sum_{j \ne i}\varepsilon_j^i e^j,
 \end{aligned}
\]
where \(i = 1,2,3\), and $\sigma \in \{-1,1\}$. For sufficiently small $T$, the six curves $\gamma^{\mathrm w^{i,\sigma}\,\mathrm v^{i,\sigma}}$ form the boundary of the PRS. Every point of the PRS is attained with at most two switches.

To compute the curves in Figure~\ref{fig:vector-six}, consider the flow for a constant control $\mathrm v \in V$. Set $\mathbf b^{\mathrm v} \doteq \sum_{j = 1}^3\mathrm v_j b^j$; its third component $(\mathbf b^{\mathrm v})_3 = \mathrm v_1 + 2\mathrm v_2 + 4\mathrm v_3$ is nonzero. The function $H$ is strictly increasing and is defined by
\(H(z) \doteq \int_0^z\frac{\dd\xi}{\rho(\xi)}.\)
With $\zeta \doteq H^{-1}(H(\mathrm x_3) + (\mathbf b^{\mathrm v})_3t)$, the flow takes the form $\Phi^{\mathrm v}_{0,t}(\mathrm x) = \mathrm x + \frac{\zeta - \mathrm x_3}{(\mathbf b^{\mathrm v})_3}\mathbf b^{\mathrm v}.$
Each boundary curve is obtained by composing two of these flows. For the constant control $\mathrm u = (1,1,-1)$, we have $\dot x_1 = \dot x_2 = 0$ and $\dot x_3 = -\rho(x_3)$. Thus, the same observation can correspond to different values of $x_3$, which affect the subsequent dynamics of the observed variables. The argument applies also for any $m \geq 3$ with
$b^j \doteq (1,j,j^2)^\top,$ \(j = 1,\ldots,m,\)
for which $2m$ elementary curves describe the boundary, while $U$ has $2^m$ vertices.
\end{example}

The strict inequalities in~\eqref{eq:facet-brackets} also imply that Example~\ref{ex:vector-hidden} remains valid for sufficiently small smooth nonzero drifts $f^0$ satisfying Assumption~\textup{(A)}.

\begin{example}\label{ex:resetting}
For a continuous-time Markov chain with controlled resetting
(cf.~\cite{Meylahn2015}), the choice $\mathrm u = e^j$ resets the
chain to state $j$ at rate $c_j > 0$. The dynamics of the probability
vector are given by~\eqref{eq:system} with $f^0 \equiv 0$,
$f^j(\mathrm x) \doteq c_j(e^j - \mathrm x)$ and
$U = \co \{e^1, \ldots, e^m\}$, where $e^j$ are the coordinate vectors.
Suppose $(\mathrm x_0)_j > 0$,
$\sum_j(\mathrm x_0)_j = 1$, the rates $c_j$ are distinct, and every $d + 1$
of the vectors $a^{e^j}$ are affinely independent ($2 \leq d < m$).
Since $\sum_j((\mathrm x_0)_j / c_j)a^{e^j} = 0$, we have $0 \in \operatorname{int}Z$,
and the preimage of each facet is a simplex with $d$ vertices.
The identity $[f^i, f^j] = c_i f^j - c_j f^i$ gives the relation:
\[
 \langle \nu_G, \D \Psi(\mathrm x_0)[f^i, f^j](\mathrm x_0)\rangle
 = (c_i - c_j)c_G,
\]
for $e^i, e^j \in U_G$, where $c_G > 0$ is the value of
$\langle \nu_G, \cdot \rangle$ on $G$. Thus, ordering
the vertices of all facets by decreasing rates ensures
\eqref{eq:facet-brackets} and compatibility in Proposition~\ref{thm:extreme-reconstruction}.
\end{example}

\section{Applications to optimal control}\label{sec:oc}

Consider the terminal optimal control problem
\begin{equation}\label{eq:oc-problem}
 \min_{u \in \U_T}\varphi(x_T^u),\quad
 c_i(x_T^u) = 0,\quad i = 1,\ldots,r,
\end{equation}
where $\varphi,c_i \in C^\infty(X;\R)$ and the set of admissible controls satisfying the terminal constraints is nonempty. The cost and the constraints define an observable $\Psi \doteq (\varphi,c_1,\ldots,c_r)$ with values in $\R^{r + 1}$. Thus, the problem reduces to minimizing the first coordinate of the PRS over the section $\mathrm z_2 = \cdots = \mathrm z_{r + 1} = 0$. The minimum cannot be attained in the interior ${\rm int}\, \cR_T^\Psi(\mathrm x_0)$ of the PRS, since decreasing the first coordinate of an interior point preserves all terminal equalities. For $r \geq 1$, the hypotheses of Proposition~\ref{prop:scalar-cheb} or Proposition~\ref{thm:extreme-reconstruction} ensure that a globally optimal control exists and has at most $r$ switches. The bound is independent of the dimensions of the state and control spaces.

To state the exact reduction, let $\mathscr W_{\partial}$ be a finite family of words of length $r + 1$ whose images $F^W(\Delta_r(T))$ cover the boundary of the PRS. We take the two alternating words in the scalar case and those associated with the facet triangulations in the vector case.
\begin{corollary}\label{cor:oc-reduction}
Under the hypotheses of Proposition~\ref{prop:scalar-cheb} or Proposition~\ref{thm:extreme-reconstruction}, the optimal value in~\eqref{eq:oc-problem} equals
\[
 \min_{\substack{W \in \mathscr W_{\partial},\ \mathbf s \in \Delta_r(T)\\
 u = \sigma^W(\mathbf s),\ c_i(x_T^u) = 0,\ i = 1,\ldots,r}}
 \varphi(x_T^u).
\]
\end{corollary}

Under condition~\emph{(i)} of Proposition~\ref{prop:scalar-cheb}, the scalar case also admits a direct proof of the bound $r$ by Pontryagin's maximum principle. Indeed, the switching function is a nontrivial linear combination of the components of $q^{u^*u^*}$ and has at most $r$ zeros.

In fact, the observation need not consist only of the quantities specified in~\eqref{eq:oc-problem}; we may add extra smooth observables $h_1,\ldots,h_k$ and take $\Psi \doteq (\varphi,c_1,\ldots,c_r,h_1,\ldots,h_k)$, without changing the original problem. This may bring the new PRS within the scope of the preceding propositions, which then give an optimal control with at most $r + k$ switches. This option is useful even without terminal constraints. For example, let $m = 1$, $U = [-1,1]$, $r = 0$, and denote \(a \doteq f^1(\mathrm x_0),\) \(b \doteq [f^0,f^1](\mathrm x_0),\) and
\(w \doteq (\D\varphi(\mathrm x_0)a)b
       - (\D\varphi(\mathrm x_0)b)a.
\)
When $w \neq 0$, the additional observable $h(\mathrm x) \doteq \langle w,\mathrm x - \mathrm x_0\rangle$ satisfies the identity
\[
 \det\bigl(\D(\varphi,h)(\mathrm x_0)a,
            \D(\varphi,h)(\mathrm x_0)b\bigr) = \norm{w}^2.
\]
Hence condition~\eqref{eq:scalar-bracket} holds for $\Psi = (\varphi,h)$, and the global minimum of the original cost is attained by a control with at most one switch for sufficiently small $T$.

\begin{example}\label{ex:oc-nonlinear}
Consider the system $\dot x_1 = u$, $\dot x_2 = \tanh x_1$, with $\mathrm x_0 = 0$, $U = [-1,1]$, and the terminal cost $\varphi(\mathrm x) \doteq \mathrm x_2 + \alpha \mathrm x_1^2$, $\alpha > 0$.
For $\Psi = (\varphi,h)$, $h(\mathrm x) \doteq \mathrm x_1$, the expression in~\eqref{eq:scalar-bracket} equals $1$. Thus, Proposition~\ref{prop:scalar-cheb} applies for sufficiently small $T$. For a prescribed terminal value $z = x_1(T) \in [-T,T]$, the bound $|u| \leq 1$ implies
\(
 x_1(t) \geq \max\{-t,z - T + t\}\), \(0 \leq t \leq T.
\)
Since $\tanh$ is increasing, integration gives $x_2(T) \geq \log\cosh z
 - 2\log\cosh\left(\frac{T - z}{2}\right)$.
Equality holds for the control taking first the value $-1$ and then $1$, with the switch at $s = (T - z) / 2$. Thus, the optimal value equals
\[
 \min_{z \in [-T,T]}\left\{
 \log\cosh z - 2\log\cosh\left(\frac{T - z}{2}\right)
 + \alpha z^2\right\}.
\]
For sufficiently small $T$, the function to be minimized is strictly convex. Its unique minimizer $z_* \in (-T,T)$ is characterized by the equation
\(
 \tanh z_* + \tanh\left(\frac{T - z_*}{2}\right)
 + 2\alpha z_* = 0.
\)
The corresponding globally optimal control has one switch.
\end{example}

Another possibility arises when the cost admits a cylindrical representation $\varphi = g \circ \Psi$, where $\Psi \colon X \to \R^d$ and $g \colon \R^d \to \R$. In this case, a global minimum of $g$ may lie in the interior of the PRS. Suppose that $g$ attains its global minimum on $\R^d$ at $\mathrm z_*$, and that for some family $\mathscr W$ of words there exists an integer vector $\mathbf n$ with $\mathsf B\mathbf n = 0$ and $\Ind(\mathbf n,\mathrm z_*) \ne 0$. Proposition~\ref{prop:index} implies $\mathrm z_* \in \cR_T^\Psi(\mathrm x_0)$ and, therefore,
\begin{equation}\label{eq:oc-index-certificate}
 \min_{u \in \U_T}\varphi(x_T^u) = g(\mathrm z_*).
\end{equation}
If terminal equalities are expressed in terms of $\Psi$, the same conclusion holds when $\mathrm z_*$ satisfies these equalities and $g(\mathrm z_*)$ is a lower bound on the corresponding section; if the controls defining the words in $\mathscr W$ are constant, this value is attained with at most $d$ switches.

\begin{example}\label{ex:oc-dubins}
Consider the Dubins system $\dot x_1 = \cos x_3$, $\dot x_2 = \sin x_3$, $\dot x_3 = u$, with $\mathrm x_0 = 0$, $U = [-1,1]$ and $T = 1$. Let $\Psi(\mathrm x) = (\mathrm x_3,\mathrm x_2)$, and take $\varphi = g \circ \Psi$, where
\[
 g(\mathrm z) \doteq P(10\, \mathrm z_1) + \mathrm z_2^2,\quad
 P(s) \doteq \tfrac14(s - 1)^2(s^2 + 3s + 3).
\]
Elementary curves corresponding to the constant controls $ \pm 1$ have graphs $(z, y_\pm(z))$, $z \in [-1,1]$, where
\[
 y_\pm (z) \doteq  \pm \bigl(1 + \cos z - 2\cos((1 \pm z) / 2)\bigr).
\]

Since $y_+(z) > y_-(z)$ for $-1 < z < 1$, the curves form a simple closed contour whose bounded interior contains $\mathrm z_+ \doteq (1 / 10,0)$ and $\mathrm z_- \doteq (-1 / 10,0)$. Its index is nonzero at both points. As $P \geq 0$ and $P(1) = 0$, formula~\eqref{eq:oc-index-certificate} establishes the global minimum $0$, attained with at most two switches. On the other hand, $P(-1) = 1$, $\D P(-1) = 0$ and $\D^2P(-1) = 1 / 2 > 0$, so $\mathrm z_-$ is a strict local minimum of $g$, but not a global one. At every terminal state corresponding to either observation, $\D\varphi = 0$; consequently, the normal adjoint in Pontryagin's maximum principle vanishes identically.
\end{example}

\section{Conclusion}\label{sec:conclusion}

The main idea of this paper is that cycles generated by a simple explicit class of nonlocal control variations admit the reconstruction of $d$-dimensional regions of the PRS from $(d - 1)$-dimensional objects, for any $T > 0$, with
a known bound on the number of switches. For the structural
classes identified in Section~\ref{sec:two}, the same mechanism
provides a complete parametrization of the PRS, with applications
to the analysis of optimal control problems.

The next natural question concerns numerical reconstruction of the PRS. One may start with the canonical
dictionary $\mathscr D$ and successively add controls from
its simplicial hull to the generating family,
with~\eqref{eq:monotone} ensuring the monotonicity
of the inner approximations as $\mathscr W$ grows. The maps $F^W$ can be computed by
numerical integration of~\eqref{eq:system} or approximated by
finite differential expansions involving the VFs and $\Psi$.
For Lipschitz approximations $\widehat F^W$ agreeing on common faces
and satisfying the uniform estimate
$\max_{W \in \mathscr W}\norm{\widehat F^W - F^W}_\infty \leq \varepsilon$,
homotopy invariance of the index certifies reachability of any point
with nonzero approximate index at distance greater than $\varepsilon$
from the approximate faces.

The choice of additional controls and words can itself be treated
as an optimization problem. One possible criterion is the volume of
the newly certified region. The exact increment
formula~\eqref{eq:terminal-increment} and the derivative
\eqref{eq:switching-derivative} can be used for a systematic
selection of control variations. The development of these methods requires conditions for convergence to the entire PRS, estimates of its rate and computational cost, and a comparison with existing approaches.

\appendices
\section{Proofs for Sections II and III}\label{app:topology}

\noindent\textit{Continuity of the flow and the terminal map.}
The set $\U_T$ is weak* closed: the affine inequalities defining
$U$ are preserved a.e. under weak* convergence by testing against
nonnegative $L^1$ functions. As $\U_T$ is bounded, its compactness follows from the Banach--Alaoglu theorem, while metrizability is a consequence of the separability of
$L^1(I;\R^m)$. On a fixed compact set of initial states the solutions
and their derivatives w.r.t. the initial states are uniformly bounded
and Lipschitz in time, by the state and variational equations and
Gr\"onwall's inequality. For a sequence of weak* convergent controls,
the Arzel\`a--Ascoli theorem ensures the existence of uniformly convergent subsequences of these solutions, and one can pass to the limit in the integral equations:
the state and variational equations are affine w.r.t. the control, and
the coefficients converge uniformly along the subsequences. Uniqueness
identifies the limits with the solution and its derivative w.r.t. the
initial state for the limiting control. Equicontinuity w.r.t. the initial states and times
(on compact sets, using bounded second derivatives of the VFs) makes the convergence uniform also in these variables. Hence $\mathcal E_T$ and $q^{uv}$ are continuous in their specified topologies. The state integral equations also give an $L^1$-Lipschitz bound for $\mathcal E_T$, and~\eqref{eq:word-control} gives Lipschitz continuity of $F^W$.

\begin{proof}[Proof of Proposition~\ref{prop:control-homotopy}]
Fix $\bar{\mathrm u} \in U$ and put
$H(a, u) \doteq u \triangleright_{aT}\bar{\mathrm u}$, $a \in [0, 1]$. This is a jointly weak*
continuous map: for each $L^1$ test function, the change due to varying
$a$ is bounded by a constant times its integral in absolute value over
the interval between the two switching times; for a fixed $a$,
weak* continuity w.r.t. $u$ is immediate. Since $H(0, u) = \bar{\mathrm u}$ and
$H(1, u) = u$, the map $(a, \xi) \mapsto \mathcal E_T(H(a, \sigma(\xi)))$
is the required homotopy, irrespective of the convexity of $U$.
\end{proof}

\begin{proof}[Proof of Proposition~\ref{prop:index}]
(i) Fix $\bar u \in \U_T$. In estimating the number of switches
for piecewise constant controls, we choose $\bar u$ to be constant
with a value taken by one of the controls $u^1, \ldots, u^p$.
For each $W \in \mathscr W$, consider the word $\bar uW$. The restrictions of $F^{\bar uW}$ to the oriented faces of $\Delta_d(T)$ are $F^W$ with sign $+1$ and $F^{\bar uW_{-j}}$ with signs $(-1)^{j + 1}$, $j = 0, \ldots, d - 1$.

Suppose first that
$\mathrm z \notin F^{\bar u W}(\partial \Delta_d(T))$
for all $W \in \mathscr W$.
Approximate the controls in $L^1$ by smooth controls with values in $U$ (using convolution and convexity of $U$). For each word $R$, the corresponding maps converge uniformly to $F^R$ on their parameter simplex. Applying~\eqref{eq:switching-derivative} with the other switching times fixed gives convergence of the partial derivatives in $L^p$, $1 \leq p < \infty$, with a uniform bound. Hence the integrals in~\eqref{eq:general-index} converge. Since $\mathrm z$ lies outside the images of the boundaries, the degrees are preserved by the straight-line homotopies between the original maps and their approximations. The integral representation of the degree~\cite{DeimlingDegree} for the smooth approximations yields, in the limit,
\begin{equation}\label{eq:index-degree}
 \Ind(\mathbf n, \mathrm z) =
 \sum_{W \in \mathscr W}n_W
 \deg(F^{\bar u W},\operatorname{int}\Delta_d(T),
      \mathrm z).
\end{equation}
Indeed, the net coefficient of the integral for any word $\bar u R$ is
$-\sum_{W \in \mathscr W}\mathsf B_R{}^Wn_W = 0$ by
\eqref{eq:incidence}.

Since the maps $F^{\bar u W}$ are Lipschitz, the images of $\partial\Delta_d(T)$ have zero $d$-dimensional Lebesgue measure. Thus~\eqref{eq:index-degree} holds on a dense subset of $\R^d \setminus \Gamma_{\mathscr W}$. The index is continuous there and hence integer-valued and constant on each connected component. At each point of this dense subset in $\Omega_{\mathbf n}$, at least one summand in~\eqref{eq:index-degree} is nonzero. By the existence property of the degree, the point belongs to the corresponding image $F^{\bar u W}(\Delta_d(T))$, $n_W \ne 0$. Their finite union is compact and therefore contains $\overline{\Omega_{\mathbf n}}$.
The inclusion of $B_{\rho(\mathrm z)}(\mathrm z)$ follows from local constancy of the index. By~\eqref{eq:word-control}, for constant $\bar u$ each control in $\sigma^{\bar uW}(\Delta_d(T))$ has at most $dN$ switches within intervals and at most $d$ between them.

(ii) Owing to the linearity of the index, $\cC(\mathscr W)$ is independent of the basis; it is contained in the compact PRS by (i) and is closed due to the local constancy of the indices outside the compact set $\Gamma_{\mathscr W}$. Extending any vector in
the integer kernel by zeros on the added words proves~\eqref{eq:monotone}.
\end{proof}

\begin{proof}[Proof of Proposition~\ref{prop:dense-certification}]
The map $(u^0, \ldots, u^{d - 1}, \mathbf s) \mapsto F^{u^0\cdots u^{d - 1}}(\mathbf s)$ is continuous on the compact space $\U_T^d \times \Delta_{d - 1}(T)$, with the weak* topology on each control factor. Indeed, for a fixed partition, weak* continuity of~\eqref{eq:word-control} follows by restricting each $L^1$ test function to the corresponding interval; moving the switching times changes the control by a quantity tending to zero in $L^1$, uniformly w.r.t. the controls. On the diagonal $u^0 = \cdots = u^{d - 1} = u$, this map equals $\mathcal E_T(u)$ for every $\mathbf s$.

Put $G \doteq \mathcal E_T \circ \sigma$ and $\rho \doteq \operatorname{dist}(\mathrm z,G(\partial P)) > 0$. Triangulate $\partial P$ and approximate the control $\sigma(a)$ at each vertex $a$ by a control $u^{i(a)}$ from the dense family. Fix a total order of the vertices. To each oriented simplex with ordered vertices $a_0,\ldots,a_{d - 1}$ assign the word $W = u^{i(a_0)}\cdots u^{i(a_{d - 1})}$, with the coefficient given by its orientation. Use the barycentric coordinates of a point on this simplex as the relative durations of the controls in reverse order, as in~\eqref{eq:word-control}. The maps $F^W$ thus define a continuous map $\widehat G \colon \partial P \to \R^d$, since the restrictions agree on common faces. The oriented triangulation of $\partial P$ thus defines a family $\mathscr W$ of words and coefficients $\mathbf n$ with $\mathsf B\mathbf n = 0$ (coefficients of identical words are added).

By uniform continuity of $\sigma$ and of the map in the first paragraph, the triangulation can be chosen sufficiently fine and the approximations at its vertices sufficiently close in the weak* topology to ensure $\norm{\widehat G - G}_{C(\partial P)} < \rho / 2$. Indeed, all controls assigned to the vertices of each simplex are then uniformly close to $\sigma(a)$ for every point $a$ of that simplex; compare the map on the corresponding word with its value on the diagonal. By homotopy invariance, the index of the resulting cycle at $\mathrm z$ equals $\deg(G,\operatorname{int}P,\mathrm z)$, which is nonzero by~\eqref{eq:degree-lift}. The same nonzero index holds throughout $B_{\rho / 2}(\mathrm z)$, since $\Gamma_{\mathscr W} = \widehat G(\partial P)$ for the family of vertex controls used in the triangulation. By~\eqref{eq:certified}, the ball is contained in $\cC(\mathscr W)$. Only finitely many controls occur in $\mathscr W$, and~\eqref{eq:monotone} gives the assertion for all sufficiently large $p$.
\end{proof}

\section{Proofs for Section IV}\label{app:structural}

\begin{proof}[Proof of Lemma~\ref{prop:complete-index}]
By Proposition~\ref{prop:index}, the PRS contains a point outside $\Gamma$.
Since $\mathcal A$ is dense in $\U_T$ and $\Gamma$ is closed,
$\mathcal E_T(\mathcal A) \setminus \Gamma$ is nonempty.
By hypothesis, this set lies in one component $O$ of $\R^d \setminus \Gamma$;
since $\mathcal A$ is dense in $\U_T$, we have $\cR_T^\Psi(\mathrm x_0) \subset \overline O \cup \Gamma$. Any point outside $\Gamma$
with nonzero index is reachable by Proposition~\ref{prop:index} and
therefore belongs to $O$, since $\partial O \subset \Gamma$.
Consequently, the index is nonzero throughout $O$ and zero on the
other components. Together with $\Gamma \subset \cR_T^\Psi(\mathrm x_0)$
this proves~\eqref{eq:complete-index}.
\end{proof}

\noindent\textit{Formula~\eqref{eq:averaged-q}.}
The chain rule along $x^v$ for the function
$(t, \mathrm x) \mapsto \Psi(\Phi^u_{t, T}(\mathrm x))$ gives
\eqref{eq:terminal-increment} (see also~\cite{sbornik}). Applying it
to $u_\theta$ and $u_{\theta + h}$ and using the continuity of $q^{uv}$,
we obtain
\[
 \frac{\mathrm d}{\mathrm d\theta}\mathcal E_T(u_\theta)
 = \int_0^Tq^{u_\theta\,u_\theta}(t)(v - u)(t)\dd t.
\]
Integrating in $\theta$, we come to the desired formula with $\overline q^{uv}$.

\begin{proof}[Proof of Proposition~\ref{prop:scalar-cheb}]
We first recall a consequence of~\eqref{eq:cheb}: if $w \in L^1(0, T)$
is nonzero and changes sign at most $d - 1$ times (disregarding its zero
set), then
\begin{equation}\label{eq:cheb-separation}
 \int_0^T q(t)w(t)\dd t \ne 0.
\end{equation}
Indeed, if $w$ has $d - 1$ sign changes at $t_1, \ldots, t_{d - 1}$,
the function $t \mapsto \det(q(t_1), \ldots, q(t_{d - 1}), q(t))$
changes sign at each of these points and is nonzero elsewhere in
$(0, T)$, by~\eqref{eq:cheb} and the constancy of the sign of the determinant for
$0 < t_1 < \cdots < t_d < T$. It is of the form
$\langle \lambda, q(t)\rangle$ and, choosing its sign suitably, we have
$w(t)\langle \lambda, q(t)\rangle \geq 0$, strictly on the nonzero set
of $w$. For fewer sign changes, add the missing nodes near $0$,
normalize the resulting vectors $\lambda$, and pass to a converging
subsequence as the additional nodes tend to $0$. The limit has unit
norm, the product remains nonnegative a.e., and the continuous
function $\langle \lambda, q(\cdot )\rangle$ has at most $d - 1$ distinct
zeros in $(0, T)$. This proves~\eqref{eq:cheb-separation}.

Suppose that \emph{(i)} holds. Fix $\tau \in [0, T]$ and
$\mathrm z \in \R^d$, and let $u$ minimize
$J(v) \doteq \norm{\mathcal E_T(v) - \mathrm z}^2 / 2$ among controls with
a prescribed restriction to $[0, \tau]$. If
$\lambda \doteq \mathrm z - \mathcal E_T(u) \ne 0$, applying
\eqref{eq:terminal-increment} to the controls $u$ and
$(1 - \varepsilon)u + \varepsilon v$, dividing by $\varepsilon$ and
letting $\varepsilon \downarrow 0$, we obtain
\[
 \int_\tau^T\langle \lambda, q^u(t)\rangle(v - u)(t)\dd t \leq 0
\]
for every $v$ with the same restriction. Consequently,
$u(t) = \operatorname{sign}\langle \lambda, q^u(t)\rangle$ at a.a.
$t \in [\tau, T]$. By~\eqref{eq:cheb}, the function
$\langle \lambda, q^u(\cdot )\rangle$ has at most $d - 1$ distinct
zeros on $(0, T)$, so $u$ has at most $d - 1$ switches on $[\tau, T]$.

Given $\mathrm z \in \mathcal E_T(\U_T)$, consider the nested compact sets
\[
 K(\tau) \doteq \{\mathcal E_T(u) \colon u \in \U_T, \
 u = -1\text{ on }[0, \tau]\}.
\]
By compactness of $\U_T$, there exists a largest $\tau_*$ with
$\mathrm z \in K(\tau_*)$: any weak* limit of controls equal to $-1$
on initial intervals of lengths tending to $\tau_*$ has the same
restriction on $[0, \tau_*]$. If $\tau_* = T$, the constant control
$-1$ attains $\mathrm z$. Otherwise, take $\tau_k\downarrow \tau_*$,
$\tau_k > \tau_*$. Let $\mathrm y_k$ be a point of $K(\tau_k)$
nearest to $\mathrm z$, and let $u_k$ be a control equal to $-1$
on $[0, \tau_k]$ with $\mathcal E_T(u_k) = \mathrm y_k$. Extending the prescribed initial
segment of a control attaining $\mathrm z$ from $\tau_*$ to $\tau_k$
gives controls converging to that control, so $\mathrm y_k \to \mathrm z$.
Since $\mathrm y_k \ne \mathrm z$, the above argument shows that
$u_k$ has at most $d - 1$ switches on $[\tau_k, T]$. Including the
possible switch at $\tau_k$, it belongs to $\mathcal B_i$ for the
word $W_i$ ending in $-1$ (zero durations are allowed). Compactness
of $\mathcal B_i$ gives $\mathrm z \in \mathcal E_T(\mathcal B_i)$.
Repeating the argument with $1$ proves~\eqref{eq:cheb-reach}.

For $\mathbf s \in \operatorname{int}\Delta_d(T)$, put $u \doteq \sigma^{W_i}(\mathbf s)$. Varying $s_j$
in~\eqref{eq:terminal-increment} gives the variational identity
\[
 \frac{\partial F^{W_i}}{\partial s_j}(\mathbf s)
 = (\mathrm u^{d - j + 1} - \mathrm u^{d - j})
 q^u(s_j),
\]
where $W_i = \mathrm u^0\cdots \mathrm u^d$, ordered as in~\eqref{eq:word-control}. In particular, the
scalar factor is $ \pm 2$. The continuity of $q^{uv}$ implies that of the derivative, whose Jacobian has constant nonzero sign by~\eqref{eq:cheb}. The inverse function theorem shows that the
image of the interior has nonempty interior and that
$\partial \cR_T^\Psi(\mathrm x_0) \subset \Gamma$. Since the image
of $\partial \Delta_d(T)$ is $\Gamma$, every preimage of $\mathrm z \notin \Gamma$ lies in $\operatorname{int}\Delta_d(T)$. The preimages are isolated and finite by compactness, have the same local degree, and give distinct controls with exactly $d$ switches. Hence $|\deg(F^{W_i},\operatorname{int}\Delta_d(T), \mathrm z)|$ equals their number, proving~\eqref{eq:complete-index} and the multiplicity assertion. For the remaining faces, $\mathcal J^{W, \mathrm z} = 0$ a.e.,
since the dimension of their images does not exceed $d - 2$.

Suppose now that \emph{(ii)} holds. Applying~\eqref{eq:cheb-separation}
to $w = v - u$ in~\eqref{eq:terminal-increment}, with $u \in \mathcal B$,
we conclude that each point of $\Gamma$ is attained by a unique
control in $\U_T$. To describe the topology of $\mathcal B$, consider the
auxiliary moment map
\[
 \mathcal M_T(u) \doteq \int_0^T(1, t, \ldots, t^{d - 1})^\top u(t)\dd t.
\]
The classical moment representation theorem
\cite[Theorem~5.1, Corollary~5.2 and Theorem~5.4]{CerfMariconda1997}
(applied to $(1 + u) / 2$) identifies each $\mathcal B_i$ homeomorphically
with the compact convex body $K \doteq \mathcal M_T(\U_T)$ and
$\mathcal B$ with $\partial K$. For interior points, the unique
representations use $d$ distinct interior switching times; the
boundary representations use at most $d - 1$ switches. Thus the
oriented boundary of $\Delta_d(T)$ for either word $W_1$ or $W_2$
is mapped to the fundamental class of $\partial K$, up to orientation: the moment parametrization
has degree $ \pm 1$ in $\operatorname{int}K$.

Due to the uniqueness of controls attaining $\Gamma$, $\mathcal E_T|_{\mathcal B}$
is a homeomorphism onto $\Gamma$. By the Jordan--Brouwer separation
theorem, $\Gamma$ separates $\R^d$ into two components; the index of
its fundamental class is $ \pm 1$ on the bounded component $O$ and
zero on the unbounded component. Since $\mathcal A \cap \mathcal B =
\emptyset$, Lemma~\ref{prop:complete-index} applies, and
$\cR_T^\Psi(\mathrm x_0) = \overline O$,
$\partial \cR_T^\Psi(\mathrm x_0) = \Gamma$. The index of the oriented
boundary of each $F^{W_i}$ being its degree, the image of each of
these maps contains $O$ and $\Gamma$. With \emph{(ii)}, this proves~\eqref{eq:cheb-reach}.

For distinct $u, v \in \mathcal B_i$, the difference $v - u$ changes
sign at most $d - 1$ times. Indeed, use their representations by the
same word, each with $d$ switching times, counted with multiplicity
and allowing endpoints. At least one switch is needed before the
first nonzero sign, at least two for each change of sign, and at least
one before the controls agree again at the end of the word. Thus $k$
changes require at least $2k + 2$ switches out of $2d$.
Under the additional hypothesis,~\eqref{eq:cheb-separation} gives
injectivity of $\mathcal E_T$ on $\mathcal B_i$. By compactness,
$\mathcal E_T|_{\mathcal B_i}$ is a homeomorphism onto the PRS, so the
PRS is homeomorphic to $K$ and hence to the closed $d$-ball.
Finally, the maps $F^W$ are Lipschitz on their parameter simplices,
by boundedness of $q^{uv}$ in~\eqref{eq:terminal-increment} and
$L^1$-Lipschitz continuity of $\sigma^W$ for words in constant
controls. Thus the observations of controls with fewer than $d$ switches
lie in a finite union of Lipschitz images of simplices of dimension
at most $d - 1$, a set of Lebesgue measure zero.
\end{proof}

\noindent\textit{Verification of~\eqref{eq:cheb}.}
Under~\eqref{eq:scalar-ad} and~\eqref{eq:scalar-triangular}, put $$q^{u,j}(t) \doteq \D \Psi(x_T^u)\D \Phi^u_{t, T}(x_t^u)g^j(x_t^u),$$ $j = 0, \ldots, d - 1$. We then have $q^{u,0} = q^u$ and, at a.a. $t$,
\[
 \dot q^{u,j}(t) = \D \Psi(x_T^u)\D \Phi^u_{t, T}(x_t^u)
 [f^0 + u(t)f^1, g^j](x_t^u),
\]
so that for $j = 0, \ldots, d - 2$,
\[
 \dot q^{u,j} = q^{u,j + 1} + u\sum_{i = 0}^{j + 1}c_i^j(x^u)q^{u,i}.
\]
By~\eqref{eq:scalar-ad}, the matrix with columns $q^{u,j}(t)$ is
invertible for small $T$, with uniformly bounded inverse, since
$q^{u,j}(t) = \D \Psi(\mathrm x_0)g^j(\mathrm x_0) + O(T)$ uniformly
w.r.t. $u$ and $t$. For $\lambda \ne 0$, put $\chi_j \doteq \langle \lambda, q^{u,j}\rangle$. Writing $\dot q^{u,d - 1}$ in the basis $(q^{u,j})_{j = 0}^{d - 1}$, we obtain $\dot \chi = A(t)\chi$ with uniformly bounded coefficients: $A_i{}^j = 0$ for $j > i + 1$ and $A_i{}^{i + 1} > 0$ a.e. for $i = 0, \ldots, d - 2$.

To estimate the number of zeros of $\chi_0$
(cf.~\cite{Dmitruk1992}), we factor the fundamental matrix
$M(t) = I + O(T)$ as $M = LR$, where
$L$ is unit lower triangular and $R$ is upper triangular. For small
$T$, the factors exist on $[0, T]$ and are absolutely continuous.
With $\chi = L\psi$, we obtain $\dot \psi = C(t)\psi$, where
$C = L^{-1}(AL - \dot L) = \dot R R^{-1}$. The first expression implies
$C_i{}^j = 0$ for $j > i + 1$ and $C_i{}^{i + 1} = A_i{}^{i + 1}$; the second
implies $C_i{}^j = 0$ for $j < i$. Thus, $C$ is upper bidiagonal and
$\chi_0 = \psi_0$. Between two distinct zeros of $\psi_i$ there
is a zero of $\psi_{i + 1}$: multiply the $i$-th equation by its
positive integrating factor and use the positivity of $C_i{}^{i + 1}$.
If $\psi_0$ had $d$ distinct zeros, then $\psi_{d - 1}$ would have a
zero and would vanish identically by the last equation. Successively
applying the same argument to the preceding equations gives $\psi \equiv 0$, contrary to $\lambda \ne 0$.
This proves~\eqref{eq:cheb} for $q^u$ uniformly for small $T$.

If $[f^1, g^j] \equiv 0$ for $j = 0, \ldots, d - 2$, then $q^{u,j}$
is the $j$-th time derivative of $q^u$. Consequently, the $j$-th
derivative of $\overline q^{uv}$ is within $O(T)$ of
$\D \Psi(\mathrm x_0)g^j(\mathrm x_0)$, uniformly w.r.t. $u, v$ and $t$.
Replacing the columns in~\eqref{eq:cheb} by their successive divided
differences divides the oriented volume by $\prod_{i < j}(t_j - t_i) > 0$.
The integral representation of divided differences then implies that the resulting columns are within $O(T)$ of
$\D \Psi(\mathrm x_0)g^j(\mathrm x_0) / j!$, $j = 0, \ldots, d - 1$.
In view of~\eqref{eq:scalar-ad}, the divided-difference matrix is nonsingular for any $0 < t_1 < \cdots < t_d < T$ and sufficiently small $T$.

\begin{proof}[Proof of~\eqref{eq:short-area}]
By Proposition~\ref{prop:scalar-cheb} and~\eqref{eq:scalar-bracket}
for the control interval $[\mathrm u, \mathrm v]$, the two elementary
curves form a simple contour bounding the PRS for small $T$.
Put $\alpha(s) \doteq \gamma^{\mathrm u\mathrm v}(s)$,
$\beta(s) \doteq \gamma^{\mathrm v\mathrm u}(T - s)$ and
$a_* \doteq a^{\mathrm v} - a^{\mathrm u}$. The difference of the terminal
observations for the two orders of $\mathrm u, \mathrm v$ vanishes
when either duration is zero; its mixed derivative at zero is
$-b^{\mathrm u\mathrm v}$. Integration gives the following expansion, uniformly in $s$:
\(
 \alpha(s) - \beta(s) = -s(T - s)(b^{\mathrm u\mathrm v} + O(T)).
\)
By~\eqref{eq:switching-derivative},
$\dot \alpha, \dot \beta = a_* + O(T)$. Finally, Green's formula and integration
by parts give the following expansion
\[
 \begin{aligned}
 A_T& = \left|\int_0^T\det \left(\alpha - \beta,
 \frac{\dot \alpha + \dot \beta}{2}\right)\dd s\right|\\
 & = |\kappa^{\mathrm u\mathrm v}|\int_0^T s(T - s)\dd s + O(T^4),
 \end{aligned}
\] which proves~\eqref{eq:short-area}.
\end{proof}

\begin{proof}[Reconstruction for~\eqref{eq:reduced}]
Recall that, for scalar absolutely continuous functions $a$ and $b$ with $a(0) \leq b(0)$, the differential inequalities $\dot a - H_0(a) \leq \dot b - H_0(b)$ a.e., with $H_0$ locally Lipschitz, imply $a(t) \leq b(t)$ (apply Gr\"onwall's inequality to the positive part of $a - b$; cf.~\cite[p.~96]{Walter1998}). The analogous statement for a prescribed terminal value follows by reversing time. In particular, $r(t) \in I_T$ for all $t \in I$. Denote by $\varphi_\pm$ the flows of $h_H \pm 1$ (extending $h_H$ smoothly with bounded first derivative, odd in (ii)) and put $\rho_\pm (t) \doteq \varphi_\pm (t, 0)$; for a reachable terminal value $\rho(T) = \zeta$, comparison of the solutions starting at $0$ and those ending at $\zeta$ gives the bounds:
\[
 \begin{aligned}
 \max \{\rho_-(t), \varphi_+(t - T, \zeta)\}& \leq \rho(t), \\
 \rho(t)& \leq \min \{\rho_+(t), \varphi_-(t - T, \zeta)\}.
 \end{aligned}
\]
Note that, whenever two solutions for the VFs $h_H + 1$ and $h_H - 1$ meet, the derivative of their difference is $2$ (in this order); thus, both bounds are realized by controls with at most one switch. In (i), integration of $g_H$ along these solutions determines the bounds of $y(T)$ for a prescribed terminal value of $r$. Due to the strict ordering of solutions as the switching time varies, both elementary curves are graphs over the same interval of terminal values of $r$; owing to~\eqref{eq:ind}, the region between them belongs to the PRS.

In (ii), $|\rho|$ satisfies the scalar equation with control $u\operatorname{sign}\rho$ on the set where $\rho \ne 0$ and $0$ a.e. on its complement; the same comparison of solutions gives the bounds:
\[
 \begin{aligned}
 \max \{0, \varphi_+(t - T,|\zeta|)\}& \leq |\rho(t)|, \\
 |\rho(t)|& \leq \min \{\rho_+(t), \varphi_-(t - T,|\zeta|)\}.
 \end{aligned}
\]
For $\zeta \geq 0$, the lower bound is attained by applying $0$ and then $1$, whereas the upper one corresponds to $1$ followed by $-1$ (for $\zeta < 0$, reflect the trajectories). Integrating $g_H$ along these solutions, we obtain two graphs bounding the PRS;
the former graph consists of $\gamma^{-1\, 0}, \gamma^{1\, 0}$, the
latter of parts of $\gamma^{-1\, 1}, \gamma^{1\,-1}$.
Each of the curves $\gamma^{1\,-1}$ and $\gamma^{-1\,1}$ can be closed by the lower graph, giving the oriented combinations $\gamma^{1\,-1} + \gamma^{-1\,0} - \gamma^{1\,0}$ and $\gamma^{-1\,1} + \gamma^{1\,0} - \gamma^{-1\,0}$. Both satisfy~\eqref{eq:incidence}. Their indices are nonzero at all points strictly between the respective curves and the lower graph. By~\eqref{eq:ind}, these regions are reachable.
Since points on the graphs are reachable by construction, this completes the proof of the reconstruction result; the estimate of two switches follows from Proposition~\ref{prop:index} with $N = 0$.
\end{proof}

In Example~\ref{ex:quadratic-observation}, the pointwise bounds for $|r(t)|$
are $\max \{0,|\mathrm z_1| - T + t\}$ and
$\min \{t,|\mathrm z_1| + T - t\}$. Integrating their squares gives the
stated bounds for $\mathrm z_2$.

\begin{proof}[Proof of Proposition~\ref{thm:extreme-reconstruction}]
Fix a facet $G$, $\mathrm u \in U_G$ and the control $u = u_G(a^{\mathrm u})$.
Write $s_i^k = T\sum_{j = 0}^{i - 1}\alpha_j^k$ for the switching times
in the $k$-th summand. For $h \in \R^m$, put $g_h = h_j f^j$.
Let $A \colon \R^m \to \R^d$ be the linear map
$Ah \doteq \D\Psi(\mathrm x_0)g_h(\mathrm x_0)$, and put
$L_G \doteq \operatorname{span}(U_G - U_G)$ for every facet $G$.
The hypotheses of Proposition~\ref{thm:extreme-reconstruction} imply that the following constants are positive:
\[
\begin{gathered}
\delta_1 \doteq \min_{G,k,i,\,\mathrm v \in \operatorname{ext}U_G}
\langle\nu_G,\D\Psi(\mathrm x_0)[f^{\mathrm v},g^{k,i}](\mathrm x_0)\rangle,\\
\delta_2 \doteq \min_{G,\,\mathrm v \in V \setminus U_G}
\langle\nu_G,a^{\mathrm v_G} - a^{\mathrm v}\rangle,\quad
\delta_3 \doteq \min_G\sigma_{\min}(A|_{L_G}).
\end{gathered}
\]
For $\delta_3$, the singular values are taken on the $(d - 1)$-dimensional space $L_G$. The minima are positive by~\eqref{eq:facet-brackets}, the definition of a facet, the injectivity of $A$ on $U_G$, and the finiteness of the facets of $Z$.
For any
$r \in \U_T$, the variational equation gives
\[
 \frac{\mathrm d}{\mathrm d t}(q^{rr}(t)h) = \D(\Psi \circ \Phi^r_{t, T})(x_t^r)
 [f(\cdot, r(t)), g_h](x_t^r) \quad {a.e.}.
\]
In particular, uniformly w.r.t. $r$ and $t$,
\begin{equation}\label{eq:facet-q-estimates}
 \begin{aligned}
 q^{rr}(t)h& = \D \Psi(\mathrm x_0)g_h(\mathrm x_0) + O(T), \\
 \frac{\mathrm d}{\mathrm d t}(q^{rr}(t)h)& = \D \Psi(\mathrm x_0)
 [f(\cdot, r(t)), g_h](\mathrm x_0) + O(T).
 \end{aligned}
\end{equation}
Integration in~\eqref{eq:averaged-q} gives~\eqref{eq:facet-q-estimates} for $\overline q^{uv}$. These $O(T)$ estimates hold uniformly for controls in $\U_T$: all corresponding trajectories lie in a common compact set for sufficiently small $T$. The finiteness of the facets and the positive constants introduced above permit the same choice of $T$ in the subsequent comparisons.

First let $v$ take values in $U_G$. By~\eqref{eq:facet-q-estimates},
the $d - 1$ vectors
$\overline q^{uv}(s_i^k)(h^{k,i} - h^{k,i - 1})$ are linearly independent
for small $T$: they differ by
$O(T)$ from the images of the independent vectors $h^{k,i} - h^{k,i - 1}$
under the linear part of $\mathrm u \mapsto a^{\mathrm u}$, which
span the hyperplane parallel to $G$. Choose their common unit normal $\lambda = \nu_G + O(T)$.
For sufficiently small $T$, the perturbations in~\eqref{eq:facet-q-estimates} are smaller than fixed fractions of $\delta_1$, $\delta_2$, and $\delta_3$. The following strict inequalities are therefore uniform in the choice of the facet and the competing control.
For every $i, k$, the function
\(
 t \mapsto \langle \lambda, \overline q^{uv}(t)(h^{k,i} - h^{k,i - 1})\rangle
\)
vanishes at $s_i^k$ and is strictly increasing by
\eqref{eq:facet-brackets} and~\eqref{eq:facet-q-estimates}, since
the controls $u_\theta$ take values in $U_G$ and the bracket is
an affine function of the control value. The derivative is bounded below by a positive constant uniformly w.r.t. $u_\theta$. Between switching times, $\zeta^k(t)$ uniquely maximizes $\langle \lambda, \overline q^{uv}(t) \cdot \rangle$ on $\co \{h^{k,0}, \ldots, h^{k,p_k}\}$, by summation of the adjacent differences. Hence $u(t)$ is the unique maximizer on $U_G$ a.e.
By~\eqref{eq:terminal-increment},
\begin{equation}\label{eq:facet-separation}
 \langle \lambda, \mathcal E_T(v) - \mathcal E_T(u)\rangle < 0
 \quad \text{if }v \ne u.
\end{equation}

For an arbitrary $v \in \U_T$, express its values as convex combinations
of vertices of $U$ using measurable coefficients, and replace each
vertex outside $U_G$ by $\mathrm v_G$; denote the resulting control
by $w$. Choose $\lambda = \nu_G + O(T)$ as above for $u, w$, allowing
$w = u$. Since $\langle \nu_G, a^{\mathrm v} - a^{\mathrm v_G}\rangle < 0$
for every $\mathrm v \in V \setminus U_G$, the first estimate
in~\eqref{eq:facet-q-estimates} gives
$\langle \lambda, \overline q^{wv}(t)(\mathrm v - \mathrm v_G)\rangle < 0$
uniformly w.r.t. the controls and $t$ for small $T$. Thus
$\langle \lambda, \mathcal E_T(v) - \mathcal E_T(w)\rangle \leq 0$,
with strict inequality unless $v = w$. Combining this with
\eqref{eq:facet-separation} for $u, w$ gives~\eqref{eq:facet-separation}
for every $v \in \U_T$ with $v \ne u$. Thus only $u$ attains $\mathcal E_T(u)$.

The compatibility assumption makes the maps $u_G$ agree on common
faces, with the same words on common simplices. Their triangulations therefore define an oriented chain $\mathbf n$ with $\mathsf B\mathbf n = 0$, whose support in the observation space is
$\Gamma = \bigcup_G\mathcal E_T(u_G(G))$. To compute its index, we triangulate $Z$ by joining a point
$a^{\bar{\mathrm u}} \in \operatorname{int}Z$, $\bar{\mathrm u} \in U$,
to the vertices of all simplices of the boundary. We define $\sigma \colon Z \to \U_T$ as follows. On a simplex joining $a^{\bar{\mathrm u}}$ to a boundary simplex with ordered vertex controls $\mathrm v^1,\ldots,\mathrm v^d$, write
\(
 \mathrm y = \beta_0a^{\bar{\mathrm u}} + \sum_{j = 1}^d\beta_j a^{\mathrm v^j}\),
 \(\beta_j \geq 0\), \(\sum_{j = 0}^d\beta_j = 1\).
The control $\sigma(\mathrm y)$ takes successively the values $\bar{\mathrm u},\mathrm v^1,\ldots,\mathrm v^d$ on intervals of lengths $T\beta_0,T\beta_1,\ldots,T\beta_d$, so that $T^{-1}\int_0^T a^{\sigma(\mathrm y)(t)}\dd t = \mathrm y$. On the boundary $\beta_0 = 0$, so $\sigma(\mathrm y)$ coincides with the prescribed control $u_G$. On intersections of simplices, the compatibility hypothesis ensures the same control after intervals of zero length are omitted.
On each simplex the switching
moments are affine functions of $\mathrm y$, with Lipschitz constants of
order $T$. Since $Z$ is convex and the triangulation is finite,
$\norm{\sigma(\mathrm y) - \sigma(\mathrm z)}_{L^1} \leq CT\norm{\mathrm y - \mathrm z}$ for all $\mathrm y, \mathrm z \in Z$. For points $\mathrm y,\mathrm z$ in different simplices, partition the segment $[\mathrm y,\mathrm z]$ at the simplex boundaries. Summation of the estimates on these subsegments proves the same bound.
To compare the resulting map with the identity, put $H_T(\mathrm y) \doteq T^{-1}(\mathcal E_T(\sigma(\mathrm y)) - \Psi(\mathrm x_0))$ and use the linear map $A$ defined above; then~\eqref{eq:terminal-increment} in its averaged form implies the identity
\[
 \begin{aligned}
 &H_T(\mathrm y) - H_T(\mathrm z) - (\mathrm y - \mathrm z)\\
 & \quad = \frac 1T\int_0^T(\overline q^{\sigma(\mathrm z)\,\sigma(\mathrm y)}(t) - A)
 (\sigma(\mathrm y) - \sigma(\mathrm z))(t)\dd t.
 \end{aligned}
\]
By~\eqref{eq:facet-q-estimates}, $\norm{\overline q^{\sigma(\mathrm z)\,\sigma(\mathrm y)} - A}_\infty$
is $O(T)$ uniformly w.r.t. $\mathrm y, \mathrm z$. Hence
$\norm{H_T(\mathrm y) - H_T(\mathrm z) - (\mathrm y - \mathrm z)} \leq CT\norm{\mathrm y - \mathrm z}$.
For $0 \leq s \leq 1$, put $H_T^s \doteq (1 - s)\id + sH_T$. Then
\[
 \norm{H_T^s(\mathrm y) - H_T^s(\mathrm z)} \geq (1 - CT)\norm{\mathrm y - \mathrm z},
 \quad \mathrm y,\mathrm z \in Z.
\]
For $CT < 1$, every $H_T^s$ is injective.
For small $T$, $H_T$ is a homeomorphism of $Z$ onto its image, preserving orientation since the linear homotopy from the identity to $H_T$ consists of injective maps. Thus the index of $\Gamma$ is $1$ in the
bounded component of its complement and $0$ outside it; the closure
of that component is homeomorphic to $Z$.

Every $u_G(a^{\mathrm u})$ takes values in a proper face of $U$, so it
does not belong to $\mathcal A$. By uniqueness of the controls attaining points of $\Gamma$,
$\mathcal E_T(\mathcal A) \cap \Gamma = \emptyset$ and
Lemma~\ref{prop:complete-index} shows that the PRS is the closure of
the bounded component. The estimate on the number of switches follows from
Proposition~\ref{prop:index} with $N = 0$, choosing a vertex of $U$ for the additional constant control.
For points of $\Gamma$, the number of switches does not exceed $d - 1$; the necessity of $d$ switches at a.a. points of the PRS for controls
with values in $V$ is established in the same way as in the proof
of Proposition~\ref{prop:scalar-cheb}.
\end{proof}

\bibliographystyle{IEEEtran}
\bibliography{references}

\begin{thebibliography}{10}
\providecommand{\url}[1]{#1}
\csname url@samestyle\endcsname
\providecommand{\newblock}{\relax}
\providecommand{\bibinfo}[2]{#2}
\providecommand{\BIBentrySTDinterwordspacing}{\spaceskip=0pt\relax}
\providecommand{\BIBentryALTinterwordstretchfactor}{4}
\providecommand{\BIBentryALTinterwordspacing}{\spaceskip=\fontdimen2\font plus
\BIBentryALTinterwordstretchfactor\fontdimen3\font minus
  \fontdimen4\font\relax}
\providecommand{\BIBforeignlanguage}[2]{{%
\expandafter\ifx\csname l@#1\endcsname\relax
\typeout{** WARNING: IEEEtran.bst: No hyphenation pattern has been}%
\typeout{** loaded for the language `#1'. Using the pattern for}%
\typeout{** the default language instead.}%
\else
\language=\csname l@#1\endcsname
\fi
#2}}
\providecommand{\BIBdecl}{\relax}
\BIBdecl

\bibitem{Gronski1978}
J.~M. Gronski, ``Classification of closed sets of attainability in the plane,''
  \emph{Pacific Journal of Mathematics}, vol.~77, no.~1, pp. 117--129, 1978.

\bibitem{KrenerSchattler1989}
A.~J. Krener and H.~Sch{\"a}ttler, ``The structure of small-time reachable sets
  in low dimensions,'' \emph{SIAM Journal on Control and Optimization},
  vol.~27, no.~1, pp. 120--147, 1989.

\bibitem{SchattlerMulti1989}
H.~Sch{\"a}ttler, ``On the structure of small-time reachable sets for
  multi-input nonlinear systems in low dimensions,'' \emph{IFAC Proceedings
  Volumes}, vol.~22, no.~3, pp. 71--76, 1989.

\bibitem{GoncharovaOvseevich2016}
E.~Goncharova and A.~Ovseevich, ``Small-time reachable sets of linear systems
  with integral control constraints: Birth of the shape of a reachable set,''
  \emph{Journal of Optimization Theory and Applications}, vol. 168, no.~2, pp.
  615--624, 2016.

\bibitem{Gusev2020SmallTime}
M.~I. Gusev, ``Asymptotic behavior of small-time reachable sets of nonlinear
  systems with isoperimetric constraints,'' \emph{Trudy Instituta Matematiki i
  Mekhaniki UrO RAN}, vol.~26, no.~1, pp. 89--101, 2020.

\bibitem{PatskoFedotov2020}
V.~S. Patsko and A.~A. Fedotov, ``Analytic description of a reachable set for
  the {Dubins} car,'' \emph{Trudy Instituta Matematiki i Mekhaniki UrO RAN},
  vol.~26, no.~1, pp. 182--197, 2020.

\bibitem{Gusev}
M.~I. Gusev, ``Computing the reachable set boundary for an abstract control
  system: Revisited,'' \emph{Ural Mathematical Journal}, vol.~9, no.~2, pp.
  99--108, 2023.

\bibitem{Furi1985Linear}
M.~Furi, P.~Nistri, M.~P. Pera, and P.~Zezza, ``Linear controllability by
  piecewise constant controls with assigned switching times,'' \emph{Journal of
  Optimization Theory and Applications}, vol.~45, no.~2, pp. 219--229, 1985.

\bibitem{Sussmann1979}
H.~J. Sussmann, ``A bang-bang theorem with bounds on the number of
  switchings,'' \emph{SIAM Journal on Control and Optimization}, vol.~17,
  no.~5, pp. 629--651, 1979.

\bibitem{SharonMargaliot2007}
Y.~Sharon and M.~Margaliot, ``Third-order nilpotency, nice reachability and
  asymptotic stability,'' \emph{Journal of Differential Equations}, vol. 233,
  no.~1, pp. 136--150, 2007.

\bibitem{Grasse1995Interior}
K.~A. Grasse, ``Reachability of interior states by piecewise constant
  controls,'' \emph{Forum Mathematicum}, vol.~7, no.~5, pp. 607--628, 1995.

\bibitem{Sontag1988Generators}
E.~D. Sontag, ``Finite-dimensional open-loop control generators for non-linear
  systems,'' \emph{International Journal of Control}, vol.~47, no.~2, pp.
  537--556, 1988.

\bibitem{Warga1981Bounding}
J.~Warga, ``On bounding, interior and covering functions,'' \emph{Journal of
  Mathematical Analysis and Applications}, vol.~82, no.~1, pp. 255--267, 1981.

\bibitem{Grasse1983Covering}
K.~A. Grasse, ``Some topological covering theorems with applications to control
  theory,'' \emph{Journal of Mathematical Analysis and Applications}, vol.~91,
  no.~2, pp. 305--318, 1983.

\bibitem{Furi1985Topological}
M.~Furi, P.~Nistri, M.~P. Pera, and P.~Zezza, ``Topological methods for the
  global controllability of nonlinear systems,'' \emph{Journal of Optimization
  Theory and Applications}, vol.~45, no.~2, pp. 231--256, 1985.

\bibitem{KryszewskiPlaskacz1994}
W.~Kryszewski and S.~Plaskacz, ``Topological methods for the local
  controllability of nonlinear systems,'' \emph{SIAM Journal on Control and
  Optimization}, vol.~32, no.~1, pp. 213--223, 1994.

\bibitem{EmelyanovEtAl2007}
S.~V. Emelyanov, S.~K. Korovin, N.~A. Bobylev, and A.~V. Bulatov,
  \emph{Homotopy of Extremal Problems: Theory and Applications}, ser. De
  Gruyter Series in Nonlinear Analysis and Applications.\hskip 1em plus 0.5em
  minus 0.4em\relax Walter de Gruyter, 2007, vol.~11.

\bibitem{Warga1988Conical}
J.~Warga, ``Higher-order conditions for conical controllability,'' \emph{SIAM
  Journal on Control and Optimization}, vol.~26, no.~6, pp. 1471--1480, 1988.

\bibitem{FangWarga1992Index}
G.~X. Fang and J.~Warga, ``A topological index condition for conical
  controllability,'' \emph{Nonlinear Analysis: Theory, Methods and
  Applications}, vol.~19, no.~10, pp. 1001--1007, 1992.

\bibitem{sbornik}
N.~I. Pogodaev and M.~V. Staritsyn, ``Exact formulae for the increment of the
  objective functional and necessary optimality conditions, alternative to
  {Pontryagin}'s maximum principle,'' \emph{Sbornik: Mathematics}, vol. 215,
  no.~6, pp. 790--822, 2024.

\bibitem{AgrachevSachkov}
A.~A. Agrachev and Y.~L. Sachkov, \emph{Control Theory from the Geometric
  Viewpoint}, ser. Encyclopaedia of Mathematical Sciences.\hskip 1em plus 0.5em
  minus 0.4em\relax Springer, 2004, vol.~87.

\bibitem{Hatcher2002}
A.~Hatcher, \emph{Algebraic Topology}.\hskip 1em plus 0.5em minus 0.4em\relax
  Cambridge University Press, 2002.

\bibitem{DeimlingDegree}
K.~Deimling, \emph{Nonlinear Functional Analysis}.\hskip 1em plus 0.5em minus
  0.4em\relax Springer, 1985.

\bibitem{CerfMariconda1997}
R.~Cerf and C.~Mariconda, ``Chebyshev measures,'' \emph{Proceedings of the
  American Mathematical Society}, vol. 125, no.~11, pp. 3321--3329, 1997.

\bibitem{Hajek1991}
\BIBentryALTinterwordspacing
O.~H{\'a}jek, ``Bilinear control: Rank-one inputs,'' \emph{Funkcialaj
  Ekvacioj}, vol.~34, no.~2, pp. 355--374, 1991. [Online]. Available:
  \url{https://fe.math.kobe-u.ac.jp/FE/FullPapers/vol34/fe34-2-13.pdf}
\BIBentrySTDinterwordspacing

\bibitem{Vakhrameev1994}
S.~A. Vakhrameev, ``A theorem on the finiteness of the switching number for
  smooth non-linear controlled systems,'' \emph{Russian Mathematical Surveys},
  vol.~49, no.~6, pp. 218--220, 1994.

\bibitem{Dmitruk1992}
A.~V. Dmitruk, ``A generalized estimate of the number of zeros for solutions of
  a class of linear differential equations,'' \emph{SIAM Journal on Control and
  Optimization}, vol.~30, no.~5, pp. 1087--1091, 1992.

\bibitem{Walter1998}
W.~Walter, \emph{Ordinary Differential Equations}, ser. Graduate Texts in
  Mathematics.\hskip 1em plus 0.5em minus 0.4em\relax New York: Springer, 1998,
  vol. 182.

\bibitem{Meylahn2015}
J.~M. Meylahn, S.~Sabhapandit, and H.~Touchette, ``Large deviations for markov
  processes with resetting,'' \emph{Physical Review E}, vol.~92, no.~6, p.
  062148, 2015.

\end{thebibliography}

\end{document}